\documentclass[11pt,a4paper]{article}

\usepackage[T1]{fontenc}
\usepackage{lmodern}
\usepackage[margin=25mm]{geometry}
\usepackage{mathtools,amssymb,amsthm,mathrsfs}
\usepackage{microtype}
\usepackage{graphicx,booktabs,needspace}
\usepackage[font=small,labelfont=bf,labelsep=period]{caption}
\usepackage[space]{cite}
\usepackage{xcolor}
\definecolor{linkblue}{RGB}{26,65,109}
\usepackage[colorlinks=true,allcolors=linkblue,bookmarksnumbered=true]{hyperref}
\hypersetup{
  pdftitle={Conditional Optimal Control and its Particle Approximations},
  pdfauthor={Rene Carmona and H. Mete Soner},
  pdfkeywords={mean field games, conditional control, particle approximations, viscosity solutions}
}

\numberwithin{equation}{section}
\newtheorem{theorem}{Theorem}[section]
\newtheorem*{mainresult}{Theorem}
\newtheorem{lemma}[theorem]{Lemma}
\newtheorem{proposition}[theorem]{Proposition}
\newtheorem{corollary}[theorem]{Corollary}
\theoremstyle{definition}
\newtheorem{assumption}[theorem]{Assumption}
\newtheorem{definition}[theorem]{Definition}
\newtheorem{example}[theorem]{Example}
\theoremstyle{remark}
\newtheorem{remark}[theorem]{Remark}

\allowdisplaybreaks[1]
\def\d{\mathrm{d}}
\DeclareMathOperator{\Law}{Law}
\def\yaxt{Y^{\alpha,\xi,t}}
\def\tauaxt{\tau^{\alpha,\xi,t}}
\def\nuaxt{\nu^{\alpha,\xi,t}}
\def\muaxt{\mu^{\alpha,\xi,t}}
\newcommand\zito[1]{z^{i \mapsto {#1}}}
\newcommand\mxtoy[2]{\mu_n^{{#1} \mapsto {#2}}}
\def\xazzt{X^{\alpha,z,t}}
\def\yazzt{Y^{\alpha,z,t}}
\def\yazti{Y^{\alpha,z,t,i}}
\def\nuant{\nu^{\alpha,\nu,t}}
\def\nuazt{\nu^{\alpha,z,t}}
\def\muamt{\mu^{\alpha,\mu,t}}
\def\muazt{\mu^{\alpha,z,t}}
\def\px{\sP_x}
\def\pyx{\sP_+}
\def\py{\sP_y}
\def\xo{\fX^\circ}
\def\rate{\sQ}
\newcommand{\ind}[1]{\mathbf{1}_{#1}}
\def\cC{{\mathcal C}}
\def\cF{{\mathcal F}}
\def\cG{{\mathcal G}}
\def\cI{{\mathcal I}}
\def\cJ{{\mathcal J}}
\def\cK{{\mathcal K}}
\def\cL{{\mathcal L}}
\def\cO{{\mathcal O}}
\def\cR{{\mathcal R}}
\def\cS{{\mathcal S}}
\def\E{\mathbb{E}}
\def\F{\mathbb{F}}
\def\P{\mathbb{P}}
\def\R{\mathbb{R}}
\def\sA{\mathscr{A}}
\def\sE{\mathscr{E}}
\def\sH{\mathscr{H}}
\def\sM{\mathscr{M}}
\def\sN{\mathscr{N}}
\def\sP{\mathscr{P}}
\def\sQ{\mathscr{Q}}
\def\sT{\mathscr{T}}
\def\sX{\mathscr{X}}
\def\sY{\mathscr{Y}}
\DeclareMathOperator{\fA}{\mathfrak{A}}
\DeclareMathOperator{\fX}{\mathfrak{X}}
\DeclareMathOperator{\fY}{\mathfrak{Y}}

\usepackage{fancyhdr}
\date{\vspace{-1em}\normalsize{\today}}

\title{Conditional Optimal Control and its Particle Approximations}
\author
{Rene Carmona\footnote{Research partially supported by AFOSR under Grant No.~FA9550-23-1-0324.
Department of Operations Research and Financial
Engineering, Princeton University, Princeton, NJ, 08540, USA, email: 
{\tt rcarmona@princeton.edu}}
\and H. Mete Soner \footnote{Research partially supported by the National Science Foundation grant DMS 2406762. 
Department of Operations Research and Financial
Engineering, Princeton University, Princeton, NJ, 08540, USA, email: 
{\tt soner@princeton.edu}.}}
\date{\today}
\begin{document}
\maketitle

\begin{abstract}
This paper aims to study the conditional control problem introduced by P.-L.~Lions in his November 2016 lectures at the
Coll\`{e}ge de France, in the setting of a discrete state space.
We provide a complete characterization of the value function as the unique viscosity solution
of the associated dynamic programming equation.
This characterization is then used to establish the convergence of
several finite particle approximations including one of Fleming--Viot type.
The problem is first presented using a closed-loop, deterministic setting, and
then it is shown to be equivalent to
the open-loop formulation that uses predictable processes as controls.


\end{abstract}

\section{Introduction}
\label{se:intro}

\emph{Conditional optimal control} (COC)
was introduced by P.-L.~Lions in his
2016 lectures at the Coll\`ege de France \cite{Lions},
and it was subsequently studied in \cite{ALL}. To formulate it,
consider a controlled diffusion $\d X^\alpha_t=\alpha_t\,\d t+\d W_t$,
where $W$ is a standard Brownian motion in $\R^d$ and $\alpha$ is an adapted control,
and let $\tau^\alpha$ be the first exit time from an open set $\cO$.
The controller minimizes
\[
\cJ(\alpha)=\int_t^T\E[\ell(u,X^\alpha_u,\alpha_u)\mid\tau^\alpha>u]\,\d u
 +\E[g(X^\alpha_T)\mid\tau^\alpha\ge T].
\]
The natural state process is the conditional law
$\mu_u=\Law(X^\alpha_u\mid\tau^\alpha>u)$. Its evolution in Wasserstein
space makes COC a McKean--Vlasov control problem related to mean field
games \cite{Car,CD,huang_large-population_2007,huang_nash_2007,HMC,LL1,LL2,LL3}.
Compared with the problems in \cite{BCC,MVJump,CGKPR,PW,SY,SY1},
conditioning introduces nonlinear, nonlocal,
unbounded operators for the state dynamics making
it mathematically challenging and particularly rich.

We study COC for a controlled continuous-time
Markov chain on a finite state space. Our analysis
leverages the fact that the conditional law solves
a closed system of ordinary differential equations on the simplex.
We consider two particle approximations. In the first, a particle that
exits immediately takes the position of a uniformly chosen particle.
This controlled Fleming--Viot process keeps the population
size fixed. In the second, particles are removed upon exit and costs
are averaged over the survivors. In particular, the denominator in the
second approximation is~random.

\Needspace{7\baselineskip}
Our main results can be summarized as follows.

\begin{mainresult}[Theorems~\ref{thm:unique}, \ref{thm:convergence},
\ref{thm:equal}, and~\ref{thm:rem-convergence}]
The value function $v$ of the conditional optimal control problem
\eqref{eqn:value} is the unique continuous viscosity solution of
\eqref{eqn:dpe} with terminal condition \eqref{eqn:terminal}.
The open-loop formulation gives the same value. The value functions
of both the Fleming--Viot and removal approximations converge to $v$.
\end{mainresult}

We use the comparison principle of Section~\ref{sec:value} and the
half-relaxed limits of Barles and Perthame \cite{BP}. For the
Fleming--Viot system, the empirical measure already takes values in
the simplex of conditional laws. For removal, the empirical measure
also records the fraction of absorbed particles. The key step in
Section~\ref{sec:removal} is to show that the limiting functions
depend only on the normalized law of the survivors.

Since the conditional law evolves deterministically, we first use
deterministic feedback controls. Predictable controls, on the other
hand, allow the original problem and its particle approximations to
be posed with the same class of admissible controls. In
Section~\ref{sec:openloop} we prove equivalence of the formulations by
convexification and mimicking.

In Section~\ref{sec:rate}, for the Fleming--Viot system we obtain a
convergence rate of $1/n$ for a smooth value function
$v$ and a one-sided estimate of the same order without smoothness.
In Section~\ref{sec:same}, we show that allowing a separate control for each particle
leaves the value unchanged.
Section~\ref{sec:numerics} provides numerical results for a smooth value function and for one with a kink.

In related work,
Carmona, Lauri\`ere, and Lions \cite{CLL-FK} introduced a soft-killing
relaxation and Carmona and Daudin \cite{CDa} characterized its value
function and proved convergence of particle approximations. Hambly and
Jettkant studied controlled Fokker--Planck equations \cite{HJ1} and
established a particle approximation with soft killing followed by
the hard-killing limit at the mean-field level \cite{HJ2}.
Carmona, Tangpi, and Zhang \cite{CTZ} derived a Pontryagin maximum
principle for diffusion models and applied it to Schr\"odinger-type
problems. For hard killing, Carmona and Lacker \cite{CaL} used
mimicking of survival-conditioned marginals to establish equivalence
of open-loop and feedback controls. Jettkant \cite{J} also studied this
equivalence and related conditional law flows to the Fleming--Viot
models of mathematical biology \cite{BHIM,EK1,FV}.

For uncontrolled Fleming--Viot systems, Ferrari and Mari\'c \cite{FM}
and Asselah, Ferrari, and Groisman \cite{AFG} treated countable and
finite spaces, respectively. Villemonais \cite{Villemonais} gave a
general approximation theorem for killed Markov processes.
Campi and Fischer \cite{CF} studied games with absorption in which
players interact through the empirical distribution of the survivors,
as in our removal scheme. Cardaliaguet, Jackson, and Souganidis
\cite{CJS} established dynamic programming and convergence results for diffusions with
absorption. Their formulation differs from COC in that they average the costs
over the initial population rather than over the surviving
population, as we do in COC.

\paragraph{Notation.}
Fix $T>0$, let $\sX=\{1,\ldots,d\}$ and $\sY=\sX\cup\{0\}$, with $0$
absorbing. For finite $\sE$, identify $\R^\sE$ with $\R^{|\sE|}$
and for $q\in \R^\sE$ and $e\in\sE$, $q(e)=q_e$. Let $\sP(\sE)$ denote the probability simplex,
and write $\nu(f)=\sum_e\nu(e)f(e)$. Set
\[
\px=\sP(\sX),\qquad \py=\sP(\sY),\qquad
\pyx=\{\nu\in\py:\nu(\sX)>0\}.
\]
The corresponding time-state domains are
\begin{align*}
\fX&=[0,T]\times\px,& \xo&=[0,T)\times\px,\\
\fY&=[0,T]\times\py,&
\fY_+&=[0,T]\times\pyx,\qquad \fY_+^\circ=[0,T)\times\pyx.
\end{align*}
The projection $\Pi:\pyx\to\px$ normalizes the measures
on $\pyx$ to the surviving mass,
\[
\Pi(\nu)(x)=\frac{\nu(x)}{\nu(\sX)},\qquad x\in\sX.
\]
On a filtered probability space $(\Omega,\P,\F)$, $\F=(\cF_t)_{0\le t\le T}$,
rich enough to support the processes below, let $\sM_t(\sE)$ be the
$\cF_t$-measurable $\sE$-valued random variables. Set
$\cI_t(\nu)=\{\xi\in\sM_t(\sE):\Law(\xi)=\nu\}$,
$\sM(\sE)=\{(t,\xi):\xi\in\sM_t(\sE)\}$ and $\sM=\sM(\sX)$.

Write $[n]=\{1,\ldots,n\}$ and $\sE^\infty=\bigcup_{n\ge0}\sE^n$,
including the empty vector. For $z\in\sE^\infty$ of length $n(z)=n>0$,
$\pi(z)=n^{-1}\sum_{i=1}^n\delta_{z_i}$ is its empirical measure and
$\zito{e}$ replaces $z_i$ by $e$. Write $n(\emptyset)=0$,
$\ind{A}$ for the indicator of $A$ and $\mathbf{1}=(1,\ldots,1)$.

\paragraph{Controls.}
A square matrix $Q$ is a \emph{transition-rate matrix}
if $Q(y',y) \ge 0$ whenever $y'\neq y$ and $Q(y',y')=-\sum_{y\neq y'} Q(y',y)$.
The entry $Q(y',y)$ represents the rate from state $y'$ to $y$,
and $\sT_m$ denotes the set of all \emph{transition-rate matrices}.
The \emph{control set} $\fA$ is a compact subset of $\sT_d\times\R_+^\sX$.
For a control $a=(Q,q) \in \fA$, define the
transition-rate matrix $\rate(\cdot,\cdot;a)$ on $\sY$ by
$\rate(0,\cdot;a) \equiv 0$ and, for $x,y\in\sX$,
\[
\rate(x,y;a)=Q(x,y)-q(x)\ind{\{x=y\}},\qquad
\rate(x,0;a)=q(x).
\]
Thus $Q$ governs jumps within $\sX$ and $q$ gives the killing rates.
Only the current row $\varrho(x;a)=\rate(x,\cdot;a)$ determines the
instantaneous dynamics and enters the running cost.
Let $\sA$ be the set of Borel maps $[0,T]\to\fA$ and $\sA_p$ be the
$\F$-predictable $\fA$-valued processes. The map
$x\mapsto\varrho(x;\alpha_t)$ specifies a deterministic feedback rule
for $\alpha\in\sA$ and may also predictably depend on past observations for
$\alpha\in\sA_p$.

\section{Conditional optimal control on a finite state space}
\label{sec:problem}
Let $g:\sX\to\R_+$ and $\ell:[0,T]\times\sX\times\R^\sY\to\R_+$
be the terminal and running costs. For notational convenience set
$\ell_a(t,x)=\ell(t,x,\varrho(x;a))$. We impose the following
assumption throughout.

\begin{assumption}\label{asm:standing}
There are constants $0<c_\star\le c^\star$ such that
\begin{itemize}
\item $\fA$ consists of all $(Q,q)\in\sT_d\times\R_+^\sX$ with
$Q(x,y)\le c_\star$ for $x\ne y$ and $q(x)\le c_\star$ for every $x$.
\item The function $\ell$ is Borel,
$\|\ell\|_\infty:=\sup_{a\in\fA}\|\ell_a\|_\infty\le c^\star$ and
$\|g\|_\infty\le c^\star$.
\item There is a continuous modulus $m_\ell:\R_+\to\R_+$ with
$m_\ell(0)=0$ such that
\[
|\ell_a(t,x)-\ell_a(s,x)|\le m_\ell(|t-s|),
\quad s,t\in[0,T],\quad x\in\sX,\quad a\in\fA.
\]
\item There is an $\cF_0$-measurable random variable uniformly distributed on $[0,1]$.
\end{itemize}
\end{assumption}

In particular, $\cI_t(\nu)$ is nonempty for all $t$ and $\nu\in\py$.

\subsection{Closed-loop formulation}\label{ssec:problem}
Fix $(t,\nu)\in\fY_+$, $\xi\in\cI_t(\nu)$ and
$\alpha\in\sA$. Write $\alpha_u=(Q_u,q_u)$ and set $\mu=\Pi(\nu)$.
Since $\alpha$ is bounded, there is a process $\yaxt$ on $\sY$,
starting from $\xi$ at time $t$ with rate matrix
$\rate(\cdot,\cdot;\alpha_u)$.
Its law $\nuant_u$ solves
\begin{equation}\label{eqn:fk}
\nuant_u(y)=\nu(y)+\int_t^u\sum_{x\in\sX}
  \nuant_s(x)\rate(x,y;\alpha_s)\,\d s,\qquad y\in\sY.
\end{equation}
Uniqueness shows that $\nuant_u$ depends on $\xi$ only through $\nu$.
Since the rates are bounded by $c_\star$,
$\tfrac{\d}{\d u} \nuant_u(\sX)\ge-c_\star \nuant_u(\sX)$ a.e.,
so $\nuant_u(\sX)\ge \nu(\sX) e^{-c_\star(u-t)}>0$.

Let $\tauaxt$ be the time of absorption at $0$ if
it happens, and set $\tauaxt=T$ if it does not hit $0$
 by $T$. Then, for every $u\in[t,T]$, $\muamt_u=\Pi(\nuant_u)$ is the
conditional law of $\yaxt_u$ given $\yaxt_u\in\sX$.
Since $0$ is absorbing, for $u<T$ this is also the
conditional law of $\yaxt_u$ given $\tauaxt>u$.
Lemma~\ref{lem:deterministic} justifies writing $\muamt_u$.
With $\mu=\Pi(\nu)$, the cost is
\begin{align*}
\cJ^\sY(t,\xi,\alpha)
 &=\int_t^T\E[\ell_{\alpha_u}(u,\yaxt_u)\mid\tauaxt>u]\,\d u
     +\E[g(\yaxt_T)\mid \yaxt_T\in\sX]\\
 &=\int_t^T\muamt_u(\ell_{\alpha_u}(u,\cdot))\,\d u+\muamt_T(g)
 =:\cJ(t,\mu,\alpha).
\end{align*}

\subsection{Conditional law dynamics}\label{ssec:claw}
For $a=(Q,q)\in\fA$, define $F(a,\mu)$ by
\begin{equation}\label{eq:F}
F(a,\mu)(x)=\sum_{y\in\sX}\mu(y)Q(y,x)
                +\mu(x)[\mu(q)-q(x)],\qquad x\in\sX.
\end{equation}
\begin{lemma}\label{lem:deterministic}
For $\nu\in\pyx$, $\mu_u=\Pi(\nuant_u)$ is the unique solution of
\begin{equation}\label{eqn:mu-eqn}
\frac{\d}{\d t} \mu_u=F(\alpha_u,\mu_u)\quad\text{a.e. on }[t,T],\qquad
\mu_t=\Pi(\nu).
\end{equation}
\end{lemma}
\begin{proof}
Let $\nu_u=\nuant_u$ and write $\dot{f}$
for the derivative of any function $f$ of time. By \eqref{eqn:fk},
for a.e.~$u$ and $x\in\sX$,
\[
\dot \nu_u(x)=\sum_{y\in\sX}\nu_u(y)Q_u(y,x)-q_u(x)\nu_u(x),
\qquad \dot \nu_u(\sX)=-\nu_u(\sX) \mu_u(q_u).
\]
Since $\nu_u(\sX)>0$, differentiation of $\mu_u(x)=\nu_u(x)/\nu_u(\sX)$ gives
\begin{align*}
\dot\mu_u(x)&=\frac{\dot\nu_u(x)}{\nu_u(\sX)}-\mu_u(x)\frac{\dot \nu_u(\sX)}{\nu_u(\sX)}\\
&=\sum_{y\in\sX}\mu_u(y)Q_u(y,x)-q_u(x)\mu_u(x)+\mu_u(q_u)\mu_u(x)
=F(\alpha_u,\mu_u)(x).
\end{align*}
The polynomial vector field is uniformly Lipschitz on the simplex.
By uniqueness, $\mu_u$ depends on the initial law $\nu$ only through
$\mu=\Pi(\nu)$.
\end{proof}

\begin{definition}\label{def:coc}
For $(t,\mu)\in\fX$, the conditional optimal control problem is to minimize
$\cJ(t,\mu,\alpha)$ over $\sA$ and its value function is given by
\begin{equation}\label{eqn:value}
v(t,\mu)=\inf_{\alpha\in\sA}\cJ(t,\mu,\alpha)
=\inf_{\alpha\in\sA}\big\{\int_t^T\muamt_u(\ell_{\alpha_u}(u,\cdot))\,\d u+
 \muamt_T(g)\big\},
\end{equation}
where the conditional law evolves according to \eqref{eqn:mu-eqn}.
\end{definition}

\section{Characterization of the value function}
\label{sec:value}
We first establish a uniform Lipschitz estimate, and then characterize
$v$ as the unique solution of
its dynamic programming equation on the closed simplex.

\subsection{Lipschitz continuity}\label{ssec:continuity}
\begin{lemma}\label{lem:continuity}
Under Assumption~\ref{asm:standing}, $0\le v\le\hat c$ and
\[
|v(t,\mu)-v(s,\eta)|\le \hat c\big(|t-s|+\|\mu-\eta\|_1\big)
\]
on $\fX$, with a constant $\hat c$ depending only on $c^\star,d,T$.
\end{lemma}
\begin{proof}
The bounds on $\ell, g$ imply that $0\le v\le c^\star(T+1)$. By \eqref{eq:F},
\begin{equation}\label{eqn:LipF}
\|F(a,\mu)-F(a,\eta)\|_1\le c_F\|\mu-\eta\|_1,\qquad a\in\fA.
\end{equation}
For a fixed control $\alpha \in \sA$,
Gr\"onwall's inequality bounds the distance between
the flows started at $\mu$ and $\eta$ by $e^{c_F T}\|\mu-\eta\|_1$.
Then, $|\cJ(t,\mu,\alpha)-\cJ(t,\eta,\alpha)|$ is bounded by
$c^\star(T+1)e^{c_F T}\|\mu-\eta\|_1$ proving the spatial estimate.
For $s\ge t$, boundedness of
$F$ gives $\|\muamt_s-\mu\|_1\le C_F(s-t)$. Hence,
\begin{align*}
|\cJ(t,\mu,\alpha)&-\cJ(s,\mu,\alpha)| \le c^\star (s-t)
+ |\cJ(s,\muamt_s,\alpha)-\cJ(s,\mu,\alpha)|\\
&\le c^\star (s-t)+ c^\star(T+1)e^{c_F T}\|\muamt_s-\mu\|_1\\
&\le c^\star (s-t)+ c^\star(T+1)e^{c_F T} C_F (s-t).
\qedhere
\end{align*}
\end{proof}

\subsection{Viscosity characterization}\label{ssec:viscosity}
COC is a deterministic control problem with a compact state space $\px$.
Moreover, the value function is continuous. Hence, Lemma 4.2 in Section I.4 of \cite{fs}
implies that the dynamic programming principle holds.
\begin{proposition}\label{pro:dpp}
For $(t,\mu)\in\fX$ and $\theta\in[t,T]$,
\[
v(t,\mu)=\inf_{\alpha\in\sA}\big\{
\int_t^\theta\muamt_u(\ell_{\alpha_u}(u,\cdot))\,\d u+
v(\theta,\muamt_\theta)\big\}.
\]
\end{proposition}
\label{prop:dpp}
The associated dynamic programming equation is
\begin{equation}\label{eqn:dpe}
-\partial_t v(t,\mu)=\sH(t,\mu,\nabla v(t,\mu)),\qquad(t,\mu)\in\xo,
\end{equation}
where
\begin{equation}\label{eqn:H}
\sH(t,\mu,\gamma)=\inf_{a\in\fA}
\{\mu(\ell_a(t,\cdot))+F(a,\mu)\cdot\gamma\},
\quad\gamma\in\R^\sX.
\end{equation}
For later use, as the rows of $Q$ sum to zero,
\eqref{eq:F} gives
\[
F(a,\mu)\cdot\gamma
=\sum_{x,y\in\sX}\mu(x)[Q(x,y)+q(x)\mu(y)][\gamma(y)-\gamma(x)].
\]
We say that $\psi\in C^1(\px)$ if it admits a continuous \emph{gradient}
$\nabla\psi:\px\to\R^\sX$ such that
\[
\psi(\eta)-\psi(\mu)=\int_0^1(\eta-\mu)\cdot
\nabla\psi\big(\mu+s(\eta-\mu)\big)\,\d s,\qquad \mu,\eta\in\px.
\]
It is clear that any two gradients differ by $c(\mu)\mathbf{1}$.
Since $F(a,\mu)\cdot \mathbf{1} =0$ for any $a,\mu$,
$\sH$ is invariant under this change. The terminal condition is
\begin{equation}\label{eqn:terminal}
v(T,\mu)=\mu(g),\qquad \mu\in\px.
\end{equation}

\begin{definition}\label{def:viscosity}
An upper semicontinuous $u:\fX\to\R$ is a viscosity subsolution of
\eqref{eqn:dpe} if, for every $\varphi\in C^2(\fX)$ and every
maximizer $(t,\mu)\in\xo$ of $u-\varphi$ on $\fX$,
\[
-\partial_t\varphi(t,\mu)\le\sH(t,\mu,\nabla\varphi(t,\mu)).
\]
A lower semicontinuous $w:\fX\to\R$ is a viscosity supersolution if,
for every $\varphi\in C^2(\fX)$ and every minimizer $(t,\mu)\in\xo$
of $w-\varphi$ on $\fX$,
\[
-\partial_t\varphi(t,\mu)\ge\sH(t,\mu,\nabla\varphi(t,\mu)).
\]
A function is a viscosity solution if its upper and lower
semicontinuous envelopes are respectively a subsolution and a
supersolution.
\end{definition}
\begin{remark}\label{rem:cost}
The inequalities apply also at the boundary of the simplex, since
all admissible flows remain in $\px$.
\end{remark}

\begin{lemma}
\label{lem:viscosity_property}
The value function defined by \eqref{eqn:value}
is a viscosity solution of \eqref{eqn:dpe}.
\end{lemma}
\begin{proof}
The result follows from Proposition~\ref{prop:dpp} by the standard viscosity argument
 \cite{cil,cl,fs}.
\end{proof}

\begin{theorem}
\label{thm:unique}
The value function $v$ is the unique continuous
viscosity solution of the dynamic programming equation \eqref{eqn:dpe}
satisfying the terminal condition \eqref{eqn:terminal}.
Moreover, if $u$ is an upper semicontinuous viscosity subsolution,
$w$ is a lower semicontinuous viscosity supersolution of \eqref{eqn:dpe} in $\fX^\circ$, and
$u(T,\mu) \le \mu(g) \le w(T,\mu)$ for all $\mu \in \px$, then
$u(t,\mu) \le v(t,\mu) \le w(t,\mu)$ for all $t \in [0,T]$, $ \mu\in \px$.
\end{theorem}
\begin{proof}
By Assumption~\ref{asm:standing} and \eqref{eqn:LipF},
\[
|\sH(t,\mu,\gamma)-\sH(s,\eta,\gamma)|
\le m_\ell(|t-s|)+(c^\star+c_F\|\gamma\|_\infty)\|\mu-\eta\|_1.
\]
The standard comparison argument \cite{cil,cl,fs} applies on the
closed simplex since the viscosity inequalities hold also at its
boundary (Remark~\ref{rem:cost}). The result follows from
Lemma~\ref{lem:viscosity_property} and comparison.
\end{proof}

\begin{example}\label{ex:3.7}
For the quadratic cost
\[
\ell_a(t,x)=L(t,x)+\tfrac12 q(x)^2+\tfrac12\sum_{y\in\sX\setminus\{x\}}Q(x,y)^2
=L(t,x)+\tfrac12\sum_{y\in\sY\setminus\{x\}}\varrho(x;a)(y)^2,
\]
the rates can be minimized separately. Indeed, a jump from $x$ to $y$
contributes $Q(x,y)[\gamma(y)-\gamma(x)]$ to the drift at $x$, and
killing contributes $q(x)[\mu(\gamma)-\gamma(x)]$. Thus, with
$h(p)=\inf_{0\le u\le c_\star}\{\tfrac12u^2-up\}$,
\[
\sH(t,\mu,\gamma)=\mu(L(t,\cdot))+\sum_x\mu(x)
\big\{h(\gamma(x)-\mu(\gamma))+\sum_{y\ne x}h(\gamma(x)-\gamma(y))\big\}.
\]
\end{example}

\section{Fleming--Viot approximation}\label{sec:fleming-viot}
We consider an $n$-particle approximation of COC and set
$\px^n:=\{\pi(z):z\in\sX^n\}$. Then, $\mu\in\px$
belongs to $\px^n$ if and only if $n\mu(x)$ is an integer
for every $x\in\sX$. We define $\py^n$ similarly and set
$\pyx^n:=\py^n\cap\pyx$.

\subsection{Finite-particle dynamics and control}\label{ssec:fvproblem}
The flow \eqref{eqn:mu-eqn} suggests a controlled Moran-type
system \cite{AFG,J}, which we now define.
Fix $z\in\sX^n$ and $\alpha\in\sA_p$. The $n$ particles
$\xazzt$ start from $z$ at time $t$ and share the control $\alpha$.
This is not a restriction, as we show in Section~\ref{sec:same}
that allowing each particle to use its own control leaves the
value function unchanged. At each killing time the particle is relocated according to
the empirical measure just before the jump. Thus for $a=(Q,q)$,
$\mu=\pi(z)$ and $\psi:\sX^n\to\R$, the generator of particle $i$ is
\[
\cL^i_a\psi(z)=\sum_{y\in\sX}[Q(z_i,y)+q(z_i)\mu(y)]
                         [\psi(\zito{y})-\psi(z)],
                         \qquad z \in \sX^n, i \in [n].
\]
For $\varphi$ continuously differentiable in time, Dynkin's formula is
\[
\E[\varphi(u,\xazzt_u)] = \varphi(t,z) +
\int_t^u\E\big[\partial_s\varphi(s,\xazzt_s)+\sum_{i=1}^n
\cL^i_{\alpha_s}\varphi(s,\cdot)(\xazzt_{s-})\big]\,\d s.
\]
With $\muazt_u=\pi(\xazzt_u)$ the Fleming--Viot cost and
the value function are given by
\[
\cJ_n(t,z,\alpha)=\E\big[\int_t^T\muazt_u(\ell_{\alpha_u}(u,\cdot))\,\d u
 +\muazt_T(g)\Big],\qquad
v_n(t,z)=\inf_{\alpha\in\sA_p}\cJ_n(t,z,\alpha).
\]

\subsection{Dynamic programming}\label{ssec:fvdp}
For $(t,z) \in \fX_n:=[0,T]\times\sX^n$, $\psi:\sX^n\to\R$, set
\[
\sH_n(t,z,\psi)=\inf_{a\in\fA}
 \big\{\pi(z)(\ell_a(t,\cdot))+\sum_{i=1}^n\cL^i_a\psi(z)\big\}.
\]
\begin{lemma}\label{lem:fv}
The value $v_n: \fX_n:=[0,T]\times\sX^n \to \R$ is continuously differentiable in time and is the
unique classical solution of
\begin{align}
-\partial_t v_n(t,z)&=\sH_n(t,z,v_n(t,\cdot)),\qquad (t,z)\in\fX_n^\circ
:= [0,T)\times\sX^n,
\label{eqn:fvdpe}\\
v_n(T,z)&=\pi(z)(g)=n^{-1}\sum_{i=1}^n g(z_i).\label{eqn:fvboudnary}
\end{align}
\end{lemma}
\begin{proof}
This finite system of ordinary differential equations has a continuous
right-hand side, Lipschitz in the unknown vector, by
Assumption~\ref{asm:standing}. It has a unique classical solution,
which equals $v_n$ by verification.
\end{proof}

\begin{lemma}\label{lem:invariant}
There exists $V_n:[0,T]\times\px^n\to\R$ such that
$v_n(t,z)=V_n(t,\pi(z))$.
\end{lemma}
\begin{proof}
For any coordinate permutation $\sigma$,
$\sH_n(t,z,\psi\circ\sigma)=\sH_n(t,\sigma z,\psi)$ and
$\pi(\sigma z)=\pi(z)$. Uniqueness in Lemma~\ref{lem:fv} gives
$v_n(t,\sigma z)=v_n(t,z)$. It is well-known that any function invariant
under permutations is a function of
the empirical measure.
\end{proof}

\subsection{Convergence}\label{ssec:fv-convergence}
For $\mu\in\px^n$ set $\mxtoy{x}y=\mu+n^{-1}(\delta_y-\delta_x)$
if $\mu(x)>0$, and $\mxtoy{x}y=\mu$ otherwise. Thus
\begin{equation}\label{pzto}
\pi(\zito{y})=\mxtoy{z_i}y,\qquad \mu=\pi(z).
\end{equation}
For $\varphi:\px^n\to\R$, set
$\Delta^n_{xy}\varphi(\mu):=n[\varphi(\mxtoy{x}y)-\varphi(\mu)]$ and define
the reduced Hamiltonian
\[
\sH_n^s(t,\mu,\varphi)=\inf_{a\in\fA}\Big\{\mu(\ell_a(t,\cdot))
 +\sum_{x,y\in\sX}\mu(x)[Q(x,y)+q(x)\mu(y)]\ \Delta^n_{xy}\varphi(\mu)\Big\}.
\]
\begin{lemma}\label{lem:fvH1}
If $\psi=\varphi\circ\pi$, then
$\sH_n(t,z,\psi)=\sH_n^s(t,\pi(z),\varphi)$.
\end{lemma}
\begin{proof}
This follows immediately from the definitions.
We provide the details for completeness.
Fix $z = (z_1,\ldots,z_n)\in \sX^n$ and set $\mu= \pi(z)$.
By \eqref{pzto}, $\pi(\zito{x})= \mxtoy{z_i}x$, and
for $\psi(z)= \varphi(\pi(z))$,
\begin{align*}
&\sum_{i \in [n]} \cL^i_a\psi (z)= \sum_{i \in [n]} \sum_{x \in \sX}
[ Q(z_i,x) + q(z_i) \pi(z)(x) ] ( \varphi( \mxtoy{z_i}x)- \varphi(\pi(z)) )\\
&\hspace{15pt}= \sum_{x' \in \sX} |\{ i \in [n] | z_i=x'\}| \sum_{x \in \sX}
[ Q(x',x) + q(x') \pi(z)(x) ] ( \varphi( \mxtoy{x'}x)- \varphi(\pi(z)) ).
\end{align*}
As $|\{ i \in [n] | z_i=x'\}| = n \pi(z)(x')= n \mu(x')$,
\begin{align*}
&\sH_n(t,z,\psi) = \inf_{a \in \fA} \big\{
\pi(z)(\ell_a(t,\cdot)) + \sum_{i \in [n]}
\cL^i_a \psi(z) \big\}\\
&\hspace{15pt}= \inf_{a \in \fA} \big\{ \mu(\ell_a(t,\cdot)) + \sum_{x' \in \sX} \sum_{x\in \sX}
n \mu(x') [ Q(x', x)+q(x') \mu(x)] [ \varphi(\mxtoy{x'}x) - \varphi(\mu)] \big\} \\
&\hspace{15pt}= \sH_n^s(t,\mu,\varphi) = \sH_n^s(t,\pi(z),\varphi).
\qedhere
\end{align*}
\end{proof}

For $(t,\mu) \in \fX$, let $\cS(t,\mu)$ be the set of all sequences
$(t^{(n)},z^{(n)}) \in \fX_n$ satisfying
\begin{equation}\label{eqn:tz}
\lim_{n\to \infty} t^{(n)}=t, \qquad
\lim_{n\to \infty}\pi(z^{(n)})=\mu.
\end{equation}

\begin{lemma}
\label{lem:fvconverge}
For a smooth function $\varphi: \fX \to \R$
and for any $n\ge1$,
set $\psi_\varphi^{(n)}(t, z):= \varphi(t,\pi(z))$ for $z \in \sX^n$.
Then, for every $(t,\mu) \in \fX$ and $(t^{(n)},z^{(n)}) \in \cS(t,\mu)$,
\begin{equation*}
\lim_{n \to \infty} \sH_n(t^{(n)}, z^{(n)}, \psi_\varphi^{(n)}(t^{(n)},\cdot))
= \sH(t,\mu, \nabla \varphi(t,\mu)).
\end{equation*}
\end{lemma}
\begin{proof}
See Appendix~\ref{app:converge}.
 \end{proof}

We use the half-relaxed limits of Barles and Perthame \cite{BP}
to prove the following.

\begin{theorem}
\label{thm:convergence}
Suppose Assumption~\ref{asm:standing} holds. Then
for every $(t,\mu) \in \fX$
\begin{equation*}
\lim_{n \to \infty} v_n(t^{(n)},z^{(n)})=v(t,\mu),
\qquad \forall (t^{(n)},z^{(n)}) \in \cS(t,\mu).
\end{equation*}
In particular, $V_n$ converges to $v$ uniformly, i.e.,
\begin{equation*}
\lim_{n \to \infty} \sup_{t \in [0,T], \mu \in \sP^n_x} |V_n(t,\mu) - v(t,\mu)|=
\lim_{n \to \infty} \sup_{(t,z) \in \fX_n} |v_n(t,z) - v(t,\pi(z))|=0.
\end{equation*}
\end{theorem}

\begin{proof}
Following Barles and Perthame \cite{BP}, we define
the upper and lower half-relaxed limits by
\[
\overline v(t,\mu):=
\limsup_{\substack{n\to\infty\\ (t^{(n)},z^{(n)})\in \cS(t,\mu)}}v_n(t^{(n)},z^{(n)}),
\qquad
\underline v(t,\mu):=
\liminf_{\substack{n\to\infty\\ (t^{(n)},z^{(n)})\in \cS(t,\mu)}}v_n(t^{(n)},z^{(n)}).
\]
They are upper and lower semicontinuous, respectively. Each jump
of $\xazzt$
changes the empirical measure by at most $2/n$ in $\ell^1$ and the
total rate is at most $ndc_\star$. Hence
$\E\|\pi(\xazzt_T)-\pi(z)\|_1\le 2dc_\star(T-t)$, uniformly in the control.
It follows that
\[
|v_n(t,z)-\pi(z)(g)|\le c^\star(1+2dc_\star)(T-t)
\quad \Rightarrow \quad
\underline v(T,\mu)=\overline v(T,\mu)=\mu(g).
\]

Let $(t_0,\mu_0)\in\xo$ minimize $\underline v-\varphi$ for a smooth
test function $\varphi$. Without loss of generality, we may assume
that the minimum is strict.
Set $\psi(t,z):=\varphi(t,\pi(z))$. Along a subsequence, still
indexed by $n$, choose $(t^{(n)},z^{(n)}),(s^{(n)},w^{(n)})\in\fX_n$
such that
\[
(v_n-\psi)(t^{(n)},z^{(n)}) = \min_{\fX_n} (v_n-\psi),
\]
\[
(\underline{v}- \varphi)(t_0,\mu_0) = \lim_{n \to \infty} (v_n-\psi)(s^{(n)},w^{(n)})
\qquad \text{and} \qquad
(t_0,\mu_0) = \lim_{n \to \infty} (s^{(n)},\pi(w^{(n)})).
\]
Every cluster point $(t_*,\mu_*)$
of $(t^{(n)},\pi(z^{(n)}))$ satisfies, along its convergent subsequence,
\begin{align*}
(\underline v-\varphi)(t_*,\mu_*)
 &\le\liminf_n(v_n-\psi)(t^{(n)},z^{(n)})\\
 &\le\lim_n(v_n-\psi)(s^{(n)},w^{(n)})=(\underline v-\varphi)(t_0,\mu_0).
\end{align*}
Since $(t_0,\mu_0)$ is a strict minimizer, we conclude that
$(t_*,\mu_*)=(t_0,\mu_0)$. Hence,
$(t^{(n)},\pi(z^{(n)}))$ converges to $(t_0,\mu_0)$, and
 $t^{(n)}<T$ eventually. At the minimum every jump
difference of $v_n$ is at least that of $\psi$. Using
\eqref{eqn:fvdpe} gives
\[
-\partial_t\psi(t^{(n)},z^{(n)})\ge\sH_n(t^{(n)},z^{(n)},\psi(t^{(n)},\cdot)).
\]
Lemma~\ref{lem:fvconverge} yields
$-\partial_t\varphi(t_0,\mu_0)\ge\sH(t_0,\mu_0,\nabla\varphi(t_0,\mu_0))$.
Thus $\underline v$ is a supersolution. The same argument, \emph{mutatis mutandis}, yields the
subsolution property of $\overline v$.

Comparison now gives $\overline v\le v\le\underline v$. Since
$\underline v\le\overline v$, both equal $v$, proving sequential
convergence. The final statement follows by compactness.
Indeed, since $\fX_n$ is compact, we may choose
$(t^{(n)},z^{(n)})\in\fX_n$ such that
\[
\sup_{(t,z)\in\fX_n}|v_n(t,z)-v(t,\pi(z))|
=|v_n(t^{(n)},z^{(n)})-v(t^{(n)},\pi(z^{(n)}))|.
\]
By compactness of $\fX$, every subsequence admits a further
subsequence, still denoted by $n$, such that
$(t^{(n)},\pi(z^{(n)}))\to(t,\mu)\in\fX$.
Along this subsequence, the preceding result and the continuity
of $v$ imply that both $v_n(t^{(n)},z^{(n)})$ and
$v(t^{(n)},\pi(z^{(n)}))$ converge to $v(t,\mu)$.
Hence, the supremum converges to zero.
\end{proof}

\section{Open-loop formulation}
\label{sec:openloop}

In this section, we formulate the COC problem using
the class of open-loop controls $\sA_p$ of all predictable
processes taking values in $\fA$. We first show
that this formulation is equivalent to that of Section~\ref{sec:problem}.
Then, in the next section we use this structure
to prove the convergence
of the finite-particle approximation obtained
by the removal of absorbed particles.

Let $(\Omega, \P, \F)$ be a filtered probability space
and $\sN=\{\sN^{x,y}\}$ be a family of Poisson random measures, where
for each $(x,y) \in \sX \times \sY$, the compensator of $\sN^{x,y}$ is
the Lebesgue measure on $[0,T]\times [0,c_\star]$ with
 $c_\star$ as in Assumption~\ref{asm:standing}.
We assume that $\sN^{x,y}$'s are independent of $\cF_0$ and of each other
and recall that we have assumed that $\cF_0$ is rich enough so that $\cI_0(\nu)$
is non-empty for each $\nu \in \py$.

Fix an admissible control $\alpha \in \sA_p$,
$ (t,\nu) \in \fY_+$, and $\xi \in \cI_t(\nu)$.
We denote by $\yaxt$ the controlled, inhomogeneous, continuous-time jump process on $[t,T]$ solving the following
stochastic differential equation driven by Poisson random measures $\{\sN^{x,y}\}$,
\begin{equation*}
\yaxt_u= \xi + \int_t^u \sum_{y\neq \yaxt_{s-}} (y-\yaxt_{s-})
\big[ \int_{[0,c_\star]} \ind{[0,\rate_s(y)]}(z) \ \sN^{\yaxt_{s-},y}(\d s, \d z)\big],
\end{equation*}
where $\rate_s(y):=\rate(\yaxt_{s-},y;\alpha_s)$,
and $\sN^{0,y} \equiv 0$ so that the state $0$ is absorbing.
Unlike in the deterministic formulation,
the probability flow $\nuaxt$ may depend on the random variable
$\xi$, not just on its distribution, because the initial data $\xi$ and
the control process $\alpha$ need not be independent.
For $u \in [t,T]$, $y \in \sY$, the law $\nuaxt _u(y):= \P(\yaxt_u=y)$ of $\yaxt$ satisfies
\begin{equation}
\label{eqn:random_fp}
\nuaxt_u(y)= \nu(y) + \int_t^u \ \E[\rate(\yaxt_s,y;\alpha_s) ]\ \d s.
\end{equation}

If $\nu =\Law(\xi) \in \pyx$, then
$\nuaxt_u \in \pyx$ for all $u \in [t,T]$ and its projection
$\muaxt_u:= \Pi(\nuaxt_u)$ is well-defined and coincides with
the conditional law of $\yaxt_u$ given $\yaxt_u\in\sX$.
We then define the cost functional by
\begin{align*}
\cJ_p(t,\xi;\alpha)&:=\int_t^T\E\big[ \ell_{\alpha_u}(u,\yaxt_u)\ |\
\tauaxt >u]\ \d u+\E\big[ g(\yaxt_T)\ |\ \yaxt_T\in\sX\big].
\end{align*}
The control problem is to minimize $\cJ_p$
over all $\alpha \in \sA_p$ and the value function
is given by
\begin{equation*}
v_p(t,\nu):= \inf_{\xi \in \cI_t(\nu)}\ \inf_{\alpha \in \sA_p}\
\cJ_p(t,\xi;\alpha), \qquad (t,\nu) \in \fY_+.
\end{equation*}

\subsection{Convexification}
\label{ssec:convex}

For the sake of generality,
the running cost $r\mapsto\ell(t,x,r)$ is not assumed to be convex.
However, the convexification does not change the problem
and the arguments in the next subsection use this result. We first
show this for the closed-loop problem defined in Section~\ref{sec:problem}.

For $t \in [0,T]$, $x \in \sX$, let $\ell_c(t,x,\cdot)$ be the convex envelope of
$\ell(t,x,\cdot)$ on the convex, compact set
\begin{equation}
\label{eq:Rx}
\cR_x:= \{ \varrho(x;a) \ :\ a \in \fA\} \subset \R^\sY.
\end{equation}
Consider the closed-loop control problem defined
in Section~\ref{sec:problem} with running cost $\ell_c(t,x,\varrho(x;a))$, and let $v_c$
be the value function of this problem.

\begin{lemma}
\label{lem:convex}
Under Assumption~\ref{asm:standing}, $v=v_c$.
\end{lemma}
\begin{proof}
Denote by $\sH_c$ the Hamiltonian \eqref{eqn:H} with the running cost
$\ell_c$. We show that $\sH_c=\sH$. Since convexification preserves
the cost bounds and the uniform time modulus, the viscosity
characterization in Theorem~\ref{thm:unique} then gives $v_c=v$.

For $r\in\cR_x$, $\mu\in\px$, and $\gamma\in\R^\sX$, set
\begin{equation*}
b_x(r;\mu,\gamma) :=\sum_{y\in\sX}r(y)\gamma(y)+r(0)\mu(\gamma).
\end{equation*}
By the definition of $F$,
\begin{equation*}
F(a,\mu)\cdot\gamma=\sum_{x\in\sX}\mu(x)
b_x(\varrho(x;a);\mu,\gamma).
\end{equation*}
Moreover, Assumption~\ref{asm:standing} ensures that, for any
collection $r_x\in\cR_x$, $x\in\sX$, there is an $a\in\fA$
such that $\varrho(x;a)=r_x$ for every $x$.
Therefore,
\begin{equation*}
\sH(t,\mu,\gamma)=\sum_{x\in\sX}\mu(x)
\inf_{r\in\cR_x} \{\ell(t,x,r)+b_x(r;\mu,\gamma)\}.
\end{equation*}
The same identity holds for $\sH_c$ with $\ell_c$ in place
of $\ell$.

For fixed $\mu,\gamma$, the function
$r\mapsto b_x(r;\mu,\gamma)$ is linear. Hence
$\ell_c(t,x,\cdot)+b_x(\cdot;\mu,\gamma)$ is the convex
envelope of $\ell(t,x,\cdot)+b_x(\cdot;\mu,\gamma)$ on
$\cR_x$, and
\[
\inf_{r\in\cR_x}
\{\ell_c(t,x,r)+b_x(r;\mu,\gamma)\}
=
\inf_{r\in\cR_x}
\{\ell(t,x,r)+b_x(r;\mu,\gamma)\}.
\]
Summing over $x$ gives $\sH_c=\sH$.
\end{proof}

\subsection{Mimicking and equivalence}
\label{ssec:mimicking}

We combine a finite-state analogue of Gyöngy’s mimicking argument \cite{G}
with Lemma~\ref{lem:convex} to prove the
equivalence between the open and closed-loop formulations.

\begin{theorem}
\label{thm:equal}
The value functions $v$ of \eqref{eqn:value} and
$v_p$ are equal to each other, i.e.,
\begin{equation*}
v_p(t,\nu) = v(t,\Pi(\nu)) \qquad \forall (t,\nu) \in \fY_+.
\end{equation*}
\end{theorem}
\begin{proof}
The assertion at $t=T$ follows from the terminal costs. Fix
$(t,\nu)\in\fY_+$ with $t<T$, $\xi\in\cI_t(\nu)$, and
$\widehat\alpha=(\widehat Q,\widehat q)\in\sA_p$.
Write $\widehat Y:=Y^{\widehat\alpha,\xi,t}$ and
$\widehat\nu_s:=\Law(\widehat Y_s)$.
For $s\in[t,T]$ and $x,y\in\sX$, when $\widehat\nu_s(x)=0$
set $Q_s(x,y)=q_s(x)=0$, and when $\widehat\nu_s(x)>0$, define
\begin{align*}
Q_s(x,y):=\E[\widehat Q_s(x,y)\mid\widehat Y_s=x],\qquad
q_s(x):=\E[\widehat q_s(x)\mid\widehat Y_s=x].
\end{align*}
These formulae
define a deterministic control $\alpha=(Q,q)\in\sA$ since
the conditional means satisfy the bounds in
Assumption~\ref{asm:standing}.
Moreover,
\begin{equation*}
\varrho(x;\alpha_s)
=\E[\varrho(x;\widehat\alpha_s)\mid\widehat Y_s=x],\qquad
\text{whenever}\ \widehat\nu_s(x)>0.
\end{equation*}

By \eqref{eqn:random_fp}, for $y\in\sY$ and $u\in[t,T]$,
\begin{equation*}
\widehat\nu_u(y)
=\nu(y)+\int_t^u
\E[\rate(\widehat Y_s,y;\widehat\alpha_s)]\,\d s
=\nu(y)+\int_t^u\sum_{x\in\sX}
\widehat\nu_s(x)\rate(x,y;\alpha_s)\,\d s.
\end{equation*}
Thus $\widehat\nu$ solves \eqref{eqn:fk} with control $\alpha$.
Uniqueness gives
\begin{equation*}
\widehat\nu_s=\nuant_s,\qquad
\Pi(\widehat\nu_s)=\muamt_s,
\qquad s\in[t,T],\quad \mu:=\Pi(\nu).
\end{equation*}
In particular, the two processes have the same survival probabilities.

Let $\ell_c(t,x,\cdot)$ be the convex envelope of
$\ell(t,x,\cdot)$ on $\cR_x$, as in Lemma~\ref{lem:convex}.
For each $x$ with $\widehat\nu_s(x)>0$, Jensen's inequality yields
\begin{equation*}
\E[\ell(s,x,\varrho(x;\widehat\alpha_s))
       \mid\widehat Y_s=x]
\ge\E[\ell_c(s,x,\varrho(x;\widehat\alpha_s))
       \mid\widehat Y_s=x] \ge\ell_c(s,x,\varrho(x;\alpha_s)).
\end{equation*}
Multiplying by $\widehat\nu_s(x)$, summing over $x\in\sX$,
and dividing by $\widehat\nu_s(\sX)>0$, we obtain
\begin{equation*}
\E[\ell_{\widehat\alpha_s}(s,\widehat Y_s)
       \mid\widehat Y_s\in\sX]
\ge\sum_{x\in\sX}\muamt_s(x)
       \ell_c(s,x,\varrho(x;\alpha_s)).
\end{equation*}
Together with equality of the conditional terminal laws, this implies
\begin{equation*}
\cJ_p(t,\xi;\widehat\alpha)
\ge\int_t^T\sum_{x\in\sX}\muamt_s(x)
       \ell_c(s,x,\varrho(x;\alpha_s))\,\d s +\muamt_T(g)
       \ge v_c(t,\mu)=v(t,\mu),
\end{equation*}
where the last equality follows from Lemma~\ref{lem:convex}.
Taking the infimum over $\xi\in\cI_t(\nu)$ and
$\widehat\alpha\in\sA_p$ gives
$v_p(t,\nu)\ge v(t,\Pi(\nu))$.
The reverse inequality follows from $\sA\subset\sA_p$.
\end{proof}

\section{Approximation by removal}
\label{sec:removal}

We now approximate COC by removing absorbed particles.
In contrast to the Fleming--Viot approximation of Section~\ref{sec:fleming-viot},
we now allow the controlled state to take values in $\sY$, but
consider the empirical measure of the particles remaining
in $\sX$. Recall that $ \sY^\infty=\cup_{n \ge 0}\sY^n$, and for $z \in \sY^\infty$,
$n(z)$ is the length of $z$, i.e., $z \in \sY^{n(z)}$.
Let $\check{\Pi}(z)\in \sX^\infty$
be the vector constructed by deleting the zero entries of $z$,
and $n_0(z) := n(\check{\Pi}(z)) \le n(z)$ be the number of non-zero entries of $z$. Then,
\begin{equation*}
\Pi(\pi(z)) = \ \pi(\check{\Pi}(z)) \in \px, \qquad \ {\text{whenever}}\ n_0(z)>0.
\end{equation*}

\subsection{Particle system}
\label{ssec:rem-problem}
Fix $z\in\sY^n$ and $\alpha\in\sA_p$. Write $Y=\yazzt$ and denote
its $i$th coordinate by $Y^i$. Each coordinate follows the jump
equation of Section~\ref{sec:openloop}, with initial state $z_i$ and
an independent copy $(\sN^{i,x,y})_{x,y}$ of the driving Poisson
random measures. Explicitly, with
$\lambda^i_s(y)=\rate(Y^i_{s-},y;\alpha_s)$,
\[
Y^i_u=z_i+\int_t^u\sum_{y\ne Y^i_{s-}}(y-Y^i_{s-})
\int_{[0,c_\star]}\ind{[0,\lambda^i_s(y)]}(r)
\,\sN^{i,Y^i_{s-},y}(\d s,\d r).
\]
The state $0$ is absorbing.
As the processes share the same control,
they need not be independent.

For a smooth function $\varphi : [0,T] \times \sY^n \to \R$ and $u \in [t,T]$,
\begin{equation}
\label{eqn:removal-ig}
\E[\varphi(u,\yazzt_u)] =\ \varphi(t,z) +
\int_t^u \E[ \partial_t \varphi(s,\yazzt_s) +
 \sum_{i \in [n]}\widehat{\cL}^i_{\alpha_s}\varphi(s,\cdot)(\yazzt_{s-})] \d s,
\end{equation}
where for $\psi : \sY^n \to \R$,
$\ a=(Q,q) \in \fA$, $i \in [n]$,
and $z=(z_1,\ldots,z_n) \in \sY^n$,
the \emph{controlled infinitesimal generator} $\widehat{\cL}^i_a$ of
the $i$th particle is given by
\begin{equation*}
\widehat{\cL}^i_a\psi (z):=
\begin{cases}
 \sum_{x \in \sX} Q(z_i,x) ( \psi(\zito{x})- \psi(z) )
+q(z_i) ( \psi(\zito{0})- \psi(z) ),&
 \text{if}\ z_i \neq 0,\\
 0 & \text{if}\ z_i=0.
\end{cases}
\end{equation*}

Recall that $n_0(z)$ is the number of nonzero entries of $z$.
Set $n_u:=n_0(\yazzt_u)$ and let $\nuazt_u=\pi(\yazzt_u)$
 be the empirical measure of $\yazzt_u$. Set $\muazt_u:= \Pi(\nuazt_u)$
 when $n_u>0$ and $\muazt_u:=0$ otherwise.
Then, $\nuazt_u \in \py^{n(z)}$ and $n(z) \nuazt_u(\sX) =n_u$.
Let $\tau^{\alpha,z,t}$ be the stopping time at which all particles are
absorbed, i.e.,
\begin{equation*}
\tau^{\alpha,z,t}:= \inf \{ u \in [t,T]\ :\ \yazzt_u=(0,\ldots,0)\} =
 \inf \{ u \in [t,T]\ :\ n_u=\nuazt_u(\sX) =0\},
\end{equation*}
with the convention that $\tau^{\alpha,z,t}=T$ when the above set is empty.
Then, $\nuazt_u \in \pyx$ for all $u \in [t,\tau^{\alpha,z,t})$,
and hence its projection
$ \muazt_u:= \Pi(\nuazt_u)$ is well-defined.
In particular, this projection is the empirical measure of
the non-absorbed particles, i.e., for any $f : \sX \to \R$,
\begin{equation*}
\frac{1}{n_u} \sum_{i \in [n]} f(\yazti_u) \ind{\{\yazti_u \neq 0\}}
= \muazt_u(f), \qquad \forall \ u \in [t,\tau^{\alpha,z,t}).
\end{equation*}

For $t\in[0,T]$ and $z\in\sY^\infty$ we average costs over the
surviving particles. The cost and value are given by
\begin{align*}
\widehat{\cJ}(t,z;\alpha)
&=\E\Big[\int_t^{\tau^{\alpha,z,t}}\muazt_u(\ell_{\alpha_u}(u,\cdot))\,\d u
   +\muazt_T(g)\ind{\{\tau^{\alpha,z,t}=T\}}\Big],\\
\widehat v(t,z)&=\inf_{\alpha\in\sA_p}\widehat{\cJ}(t,z;\alpha).
\end{align*}
The terminal payoff is zero if no particle survives at time $T$.
Set $\sY_n^\circ:=\sY^n\setminus\{(0,\ldots,0)\}$,
and $\sY_\infty^\circ := \bigcup_{n>0} \sY^\circ_n$.
The boundary conditions are
\begin{equation}\label{eqn:nboundary}
\widehat v(t,(0,\ldots,0))=0,\quad
\widehat v(T,z)=\Pi(\pi(z))(g)=\pi(\check\Pi(z))(g),
\quad t \in[0,T], \ z\in\sY_\infty^\circ.
\end{equation}
Deleting initially
absorbed particles leaves both the dynamics of the survivors and the costs
unchanged. Thus
\begin{equation}
\label{eqn:inv}
\widehat{v}(t,z)= \widehat{v}(t,\check{\Pi}(z)), \qquad
\forall \ (t,z) \in [0,T] \times \sY^\circ_\infty.
\end{equation}

Although $\widehat{v}$ is defined on all of $\sY^\infty$, to develop
the dynamic programming approach, it is convenient to restrict $\widehat{v}$
to $\sY^n$. Let $\widehat{v}_n:= {\widehat{v}|}_{\sY^n}$ be this restriction.
The following result is classical in stochastic optimal control \cite{fs}.
\begin{lemma}
\label{lem:nviscosity}
The value function $\widehat{v}_n$ is the unique classical solution of the following equation
\begin{equation}
\label{eqn:ndpe}
-\partial_t \widehat{v}_n(t,z) = \widehat{\sH}_n(t,z,\widehat{v}_n(t,\cdot)),
\qquad t \in [0,T), \ z \in \sY_n^\circ,
\end{equation}
with the boundary condition \eqref{eqn:nboundary},
where for $t \in [0,T]$, $z \in \sY_n^\circ$ and
$\psi:\sY^n \to \R$, the Hamiltonian is given by
\begin{equation*}
\widehat{\sH}_n(t,z,\psi):= \inf_{a \in \fA}
\{ \Pi(\pi(z))(\ell_a(t,\cdot)) + \sum_{i \in [n]}
\widehat{\cL}^i_a\psi(z) \}.
\end{equation*}
\end{lemma}
\begin{proof}
As the set $\sY_n^\circ$ is finite, the dynamic programming equation \eqref{eqn:ndpe}
 is a finite-dimensional ordinary differential equation for the vector
 $(\widehat{v}_n(t,z))_{z \in \sY_n^\circ}$.
 By the Carathéodory theorem, it admits a unique classical solution.
 A standard verification theorem in optimal control then
 shows that this solution coincides with the value function.
\end{proof}

\begin{remark}
For fixed $n$, permutation invariance implies that
$\widehat v_n(t,z)$ depends on $z$ only through
the empirical measure $\pi(z)$. However, when $n$
varies, the empirical measure alone need not determine
the value. More explicitly, for two $z,z' \in \sY^\infty$
with $\pi(z)=\pi(z')$, we have
$\widehat v(t,z)=\widehat v(t,z')$ whenever $n(z)=n(z')$,
but this equality may fail when $n(z)\ne n(z')$.
This is because the exit time $\tau^{\alpha,z,t}$
is the maximum of the exit times of all particles
and may increase with the initial number of non-zero
particles.
\end{remark}

\subsection{Limiting functions}
\label{ssec:rem-functions}

We employ the Barles--Perthame technique as done in
subsection \ref{ssec:fv-convergence}. For $(t,\nu)\in \fY$, set
\begin{align*}
\overline{v}(t,\nu)& := \sup \big\{ \limsup_{n \to \infty} \widehat{v}_n(t^{(n)},z^{(n)})\ :\
(t^{(n)},z^{(n)})_n \in \widehat{\cS}(t,\nu)\ \big\},\\
\underline{v}(t,\nu)& := \inf \big\{ \liminf_{n \to \infty} \widehat{v}_n(t^{(n)},z^{(n)})\ :\
(t^{(n)},z^{(n)})_n \in \widehat{\cS}(t,\nu)\ \big\},
\end{align*}
where $\widehat{\cS}(t,\nu)$ is the set of all sequences
$(t^{(n)},z^{(n)}) \in [0,T] \times \sY^n$ satisfying
\begin{equation}\label{eqn:ty}
\lim_{n\to \infty} t^{(n)}=t, \qquad
\lim_{n\to \infty}\pi(z^{(n)})=\nu.
\end{equation}
In these definitions, we also allow sequences whose particle numbers
tend to infinity along a subsequence.

\begin{proposition}
\label{pro:inv} There are $\underline{V}, \overline{V} :\fX \to \R$ such that
\begin{equation*}
\underline{v}(t,\nu) =\underline{V}(t,\Pi(\nu)), \quad
\overline{v}(t,\nu) =\overline{V}(t,\Pi(\nu)), \qquad
\forall (t,\nu) \in \fY_+ = [0,T] \times \pyx.
\end{equation*}
\end{proposition}
\begin{proof}
We prove the assertion only for $\overline v$. The same construction
with lower limits gives the assertion for $\underline v$.
Viewing $\px$ as a subset of $\py$, we let
$\overline V$ be the restriction of $\overline v$ to $\fX$.
We continue showing that $\overline V$ satisfies the claimed
identity.

Fix $(t,\nu)\in\fY_+$ and choose a sequence $(t^{(n)},z^{(n)})
\in \widehat{\cS}(t,\nu)$ realizing
the upper limit $\overline{v}(t,\nu)$ at $(t,\nu)$ on a subsequence.
Delete the zero entries and put
$\tilde z^{(n)}=\check\Pi(z^{(n)})$, $k_n=n_0(z^{(n)})$. Then
$\widehat v_n(t^{(n)},z^{(n)}) = \widehat v_{k_n}(t^{(n)},\tilde z^{(n)})$ and
\[
\lim_{n} \frac{k_n}{n}=\lim_{n \to \infty} \pi(z^{(n)})(\sX) = \nu(\sX)>0,\qquad
\lim_{n} \pi(\tilde z^{(n)})=\lim_{n} \Pi(\pi(z^{(n)})) = \Pi(\nu).
\]
Thus $k_n\to\infty$ and we can pass to a subsequence on which $k_n$
is strictly increasing. By \eqref{eqn:inv},
\[
\overline v(t,\nu)=\lim_n\widehat v_n(t^{(n)},z^{(n)})
=\lim_n\widehat v_{k_n}(t^{(n)},\tilde z^{(n)})
\le\overline V(t,\Pi(\nu)).
\]

Conversely, take a sequence $(t^{(n)},z^{(n)})
\in \widehat{\cS}(t,\Pi(\nu))$ realizing $\overline V(t,\Pi(\nu))$.
By the same deletion argument we may suppose $z^{(n)}\in\sX^n$.
Append $\lfloor n\nu(0)/\nu(\sX)\rfloor$ zeros to $z^{(n)}$, obtaining
$\hat z^{(n)}$ of length $m_n := n+ \lfloor n\nu(0)/\nu(\sX)\rfloor$.
Then $n/m_n\to\nu(\sX)$ and
\[
\pi(\hat z^{(n)})=\frac{n}{m_n}\pi(z^{(n)})
  +\Big(1-\frac{n}{m_n}\Big)\delta_0.
\]
Hence, $\lim_{n }\ \pi(\hat z^{(n)}) = \nu$.
Again \eqref{eqn:inv} gives
$\widehat v_{m_n}(t^{(n)},\hat z^{(n)})=\widehat v_n(t^{(n)},z^{(n)})$.
Taking upper limits yields $\overline v(t,\nu)\ge\overline V(t,\Pi(\nu))$.
\end{proof}

For $(t,\nu)\in\fY_+$ and $\Gamma\in\R^\sY$ the limiting Hamiltonian is
\[
\widehat{\sH}(t,\nu,\Gamma)=\inf_{a\in\fA}
\big\{\Pi(\nu)(\ell_a(t,\cdot))+
\sum_{x\in\sX}\nu(x)\big[\sum_{y\in\sX}Q(x,y)\Gamma(y)
+q(x)(\Gamma(0)-\Gamma(x))\big]\big\}.
\]

\begin{lemma}
\label{lem:remconverge}
For a smooth function $\varphi: \fY\to \R$, $t\in [0,T]$, and $z \in \sY^\infty$
with $n(z)>0$, set $ \psi_{\varphi}(t,z) := \varphi(t,\pi(z))$.
Let $ \psi_{\varphi}^{(n)}$ be the restriction of $ \psi_{\varphi}$ to $\sY^n$.
Then, for $(t,\nu)\in \fY_+$, $(t^{(n)},z^{(n)})_n \in \widehat{\cS}(t,\nu)$,
\begin{equation*}
\lim_{n \to \infty} \widehat{\sH}_n(t^{(n)}, z^{(n)}, \psi_{\varphi}^{(n)}(t^{(n)},\cdot))=
\widehat{\sH}(t,\nu,\nabla \varphi(t,\nu)).
\end{equation*}
\end{lemma}
\begin{proof}
See Appendix~\ref{app:converge1}.
\end{proof}

Consider the nonlinear equation
\begin{equation}
\label{eqn:eq1}
-\partial_t v(t,\nu) =
\widehat{\sH}(t,\nu,\nabla v(t,\nu)),
\qquad \text{on}\ \fY_+^\circ= [0,T) \times \pyx.
\end{equation}

The viscosity sub- and supersolutions of \eqref{eqn:eq1} are defined
classically by using test functions in $\cC^2(\fY)$.
The following is an immediate corollary to Lemma \ref{lem:remconverge}.

\begin{corollary}
\label{lem:bp1}
$\overline{v}$ is a viscosity subsolution
and $\underline{v}$ is a supersolution of \eqref{eqn:eq1}.
\end{corollary}

In the next subsection, we show that $ \overline{V}$ is a viscosity
subsolution and $\underline{V}$ is in fact a viscosity supersolution of \eqref{eqn:dpe}.

\subsection{Convergence}
\label{ssec:rem-convergence}

Let $\sH$ be as in \eqref{eqn:H}.

\begin{lemma}
\label{lem:remH1}
For a smooth function $\varphi: \px \to \R$ and $\nu \in \pyx$, set
$\psi_{\varphi}(\nu):= \varphi(\Pi(\nu))$. Then,
\begin{equation*}
\widehat{\sH}(t,\nu,\nabla \psi_{\varphi}(\nu))= \sH(t,\Pi(\nu),\nabla \varphi(\Pi(\nu))),
\qquad \forall (t,\nu) \in \fY_+.
\end{equation*}
\end{lemma}
\noindent
If $\psi:\pyx \to \R$ satisfies $\psi=\psi_\varphi$ only locally,
then their derivatives agree and the above result still holds.
\begin{proof}
This is a direct calculation. We provide the details for completeness. We fix $\nu \in \pyx$ with $\mu = \Pi(\nu)$,
let $\gamma \in \R^\sX$ be a gradient of $\varphi$ at $\mu$, and set
\begin{equation*}
\Gamma(0)= 0, \quad
\Gamma(x)=\frac{\gamma(x)-\mu(\gamma)}{\nu(\sX)},
\ \ x \in \sX.
\end{equation*}
Then, $\Gamma$ is a gradient of $\psi_{\varphi}$ at $\nu$. By the definitions,
\begin{align*}
 \sum_{x' \in \sX} \sum_{x\in \sX}& Q(x',x)\nu(x') \Gamma(x)\\
 = & \sum_{x' \in \sX} \sum_{x\in \sX} Q(x',x)\mu(x') \gamma(x)
 - \sum_{x' \in \sX} \big[ \sum_{x\in \sX} Q(x',x)] \frac{\nu(x')}{\nu(\sX)^2}
\big(\sum_{\tilde{x}\in\sX}\nu(\tilde{x})\gamma(\tilde{x})\big)\\
= & \sum_{x' \in \sX} \sum_{x\in \sX} Q(x',x)\mu(x') \gamma(x),
\end{align*}
and
\begin{align*}
\sum_{x'\in\sX}q(x')\nu(x')[\Gamma(0)-\Gamma(x')]
&=\mu(q)\mu(\gamma)-\mu(q\gamma).
\qedhere
\end{align*}
\end{proof}

We are now ready to prove the convergence result.

\begin{theorem}
\label{thm:rem-convergence}
Let $v$ be the value function
of the COC problem and suppose Assumption~\ref{asm:standing} holds. Then
for every $(t,\nu)\in\fY_+$,
\begin{equation*}
\lim_{n \to \infty} \widehat{v}_n(t^{(n)},z^{(n)})=v(t,\Pi(\nu)),
\qquad \forall (t^{(n)},z^{(n)}) \in \widehat{\cS}(t,\nu).
\end{equation*}
In particular, for every $\rho\in(0,1]$,
\[
\lim_{n\to\infty}
\sup_{\substack{t\in[0,T],\ z\in\sY^n\\n_0(z)\ge\rho n}}
|\widehat v_n(t,z)-v(t,\Pi(\pi(z)))|=0.
\]
\end{theorem}
\begin{proof}
We use the viscosity definition in its equivalent local form.
Let $(t_*,\mu_*)\in\fX^\circ$ be a local maximizer of
$\overline V-\varphi$, where $\varphi$ is a smooth test function.
Choose $\nu_*\in\pyx$ such that
$\nu_*(0)=0$ and $\Pi(\nu_*)=\mu_*$, and define, locally near
$(t_*,\nu_*)$,
\[
\psi(t,\nu):=\varphi(t,\Pi(\nu)).
\]
Since
$\overline v(t,\nu)=\overline V(t,\Pi(\nu))$,
the point $(t_*,\nu_*)$ is a local maximizer of
$\overline v-\psi$.
The viscosity subsolution property of $\overline v$ and
Lemma~\ref{lem:remH1} imply that
\begin{equation*}
-\partial_t\varphi(t_*,\mu_*)
=-\partial_t\psi(t_*,\nu_*)
\le\widehat{\sH}(t_*,\nu_*,\nabla_\nu\psi(t_*,\nu_*))
=\sH(t_*,\mu_*,\nabla_\mu\varphi(t_*,\mu_*)).
\end{equation*}
Thus $\overline V$ is a viscosity subsolution of
\eqref{eqn:dpe}.
The same argument, applied at a local minimum of
$\underline V-\varphi$, gives the reverse inequality and
shows that $\underline V$ is a viscosity supersolution.

Define $G(z):=\Pi(\pi(z))(g)$ when $n_0(z)>0$ and
$G(z):=0$ otherwise.
With $k\ge1$ survivors a jump changes $G$ by at most
$2\|g\|_\infty/k$, including the loss of the last particle.
The total rate is at most $kdc_\star$. Hence the generator applied to
$G$ is uniformly bounded and \eqref{eqn:removal-ig} gives
\[
|\widehat v_n(t,z)-G(z)|\le C(T-t).
\]
As in Theorem~\ref{thm:convergence}, it follows that
$\underline V(T,\mu)=\overline V(T,\mu)=\mu(g)$ for all $\mu\in\px$.

Let $v$ be the value function defined by \eqref{eqn:value}.
Then, by Theorem~\ref{thm:unique}, we have
$\overline{V} \le v \le \underline{V}$. Also by construction,
$\underline{V} \le \overline{V}$. Hence, they are all equal to each other.
Sequential convergence follows as in Theorem~\ref{thm:convergence}.
For the uniform assertion, fix $\rho>0$ and use compactness of
$[0,T]\times\{\nu\in\py:\nu(\sX)\ge\rho\}$ together with
sequential convergence and continuity of $v\circ\Pi$.
\end{proof}

\begin{remark}[Shift invariance]\label{rem:shift}
The COC problem is invariant under the transformation $\ell\mapsto\ell-c$, $g\mapsto g-c$, under which the value becomes $v-c\,(T-t+1)$ and the optimal controls are unchanged.
The Fleming--Viot problem shares this invariance, but the removal problem does not, because the cost after extinction stays equal to $0$.
\end{remark}

\section{A rate of convergence}
\label{sec:rate}

In this section, we prove a $1/n$ convergence rate when the value
function is smooth. A similar approach is outlined in \cite[Section~4]{CDa}
for the soft-killing problem in continuous space.
However, differentiability generally holds only under convexity
assumptions. Without smoothness of the value function, one
typically expects $1/\sqrt{n}$ convergence
as proved by Cecchin \cite{Cec} for standard mean-field optimal control problems
with a finite state space, and by Daudin, Delarue and Jackson \cite{DDJ}
for continuous spaces.
\begin{theorem}
\label{thm:fv-rate}
Suppose that the mean-field value function $v$ admits a $C^{1,2}$
extension to $[0,T]\times U$, where $U\subset\R^{\sX}$ is an open
neighborhood of the closed simplex $\px$. Assume that
\begin{equation*}
M:=\sup_{(t,\mu)\in[0,T]\times\px}
\|D^2_{\mu\mu}v(t,\mu)\|_{\mathrm{op}}<\infty.
\end{equation*}
Let $v_n$ be as in Section~\ref{sec:fleming-viot}.
Then, for every $n\ge1$, $t\in[0,T]$, and $z\in\sX^n$,
\begin{equation}\label{eq:fv-rate}
|v_n(t,z)-v(t,\pi(z))|\le \frac{d c_\star M (T-t)}{n}.
\end{equation}
\end{theorem}
\begin{proof}
Recall $\pi$ and $\sH_n$ from Section~\ref{sec:fleming-viot}.
By Assumption~\ref{asm:standing},
\begin{equation*}
\sup_{a=(Q,q)\in\fA}\max_{x\in\sX}
\big\{q(x)+\sum_{y\ne x}Q(x,y)\big\}=d c_\star.
\end{equation*}
Set $w_n(t,z):=v(t,\pi(z))$. Fix $t,z$ and write $\mu=\pi(z)$.
For $x=z_i$ and $y\ne x$, the segment joining $\mu$ and
$\mu+n^{-1}(\delta_y-\delta_x)$ lies in the simplex.
Taylor's formula, with $|\delta_y-\delta_x|^2=2$, gives
\begin{equation}\label{eq:fv-taylor}
\left|w_n(t,z^{i\mapsto y})-w_n(t,z)
 -\frac1n[\partial_{\mu(y)}v(t,\mu)
              -\partial_{\mu(x)}v(t,\mu)]\right|
\le\frac{M}{n^2}.
\end{equation}
Also,
\begin{equation*}
F(a,\mu)\cdot\nabla_\mu v = \sum_x\mu(x)\sum_{y\ne x}[Q(x,y)+q(x)\mu(y)]
 [\partial_{\mu(y)}v-\partial_{\mu(x)}v],
\end{equation*}
and the total jump rate is at most $n d c_\star$.
Multiplying by the nonnegative rate
$Q(z_i,y)+q(z_i)\mu(y)$ and summing over particles and destinations yields,
uniformly over $a\in\fA$,
\begin{equation*}
\left|\sum_{i=1}^n\cL^i_a w_n(t,\cdot)(z)
       -F(a,\mu)\cdot\nabla_\mu v(t,\mu)\right|
\le n d c_\star \ \frac{M}{n^2} = \frac{d c_\star M}{n}.
\end{equation*}
Adding the common running cost and taking infima yields
\begin{equation*}
\left|\sH_n(t,z,w_n(t,\cdot))
 -\sH(t,\mu,\nabla_\mu v(t,\mu))\right|\le\frac{d c_\star M}{n}.
\end{equation*}
Since $v$ is smooth, its viscosity equation \eqref{eqn:dpe} holds
pointwise, including the simplex boundary. Therefore
\begin{equation}\label{eq:fv-residual}
\left|\partial_t w_n(t,z)+\sH_n(t,z,w_n(t,\cdot))\right|
\le\frac{d c_\star M}{n}.
\end{equation}
Let $\varepsilon_n=Md c_\star/n$ and define
\begin{equation*}
w_n^\pm(t,z):=w_n(t,z)\pm\varepsilon_n(T-t).
\end{equation*}
The particle Hamiltonian depends on its last argument only through
jump differences and hence is unchanged by adding a spatial constant.
It follows from \eqref{eq:fv-residual} that
\begin{equation*}
-\partial_t w_n^-\le\sH_n(t,z,w_n^-(t,\cdot)),\qquad
-\partial_t w_n^+\ge\sH_n(t,z,w_n^+(t,\cdot)).
\end{equation*}
Both functions have terminal value $\pi(z)(g)$. Comparison
principle for \eqref{eqn:fvdpe} thus gives
$w_n^-\le v_n\le w_n^+$, proving \eqref{eq:fv-rate}.
\end{proof}

\begin{remark}
The estimate concerns deterministic initial empirical measures. If an
initial configuration $z^{(n)}$ approximates a prescribed measure $\mu$,
then
\begin{equation*}
|v_n(t,z^{(n)})-v(t,\mu)|
\le\frac{d c_\star M(T-t)}n
 +|v(t,\pi(z^{(n)}))-v(t,\mu)|.
\end{equation*}
In particular, an order $1/n$ approximation of the initial measure
preserves this rate under the stated smoothness hypothesis.
\end{remark}

Even though the above proof requires the smoothness of the value function,
an upper bound of order $1/n$ holds in general.
Section~\ref{sec:numerics} illustrates how far the particle value can fall below $v$.

\begin{proposition}\label{prop:upper}
There is a constant $C$, depending on $d$, $c_\star$, $\|\ell\|_\infty$, $\|g\|_\infty$ and $T$, such that for all $n$, $t$ and $z$,
\begin{equation*}
v_n(t,z)\le v(t,\pi(z))+\frac{C\,(T-t)}{n}.
\end{equation*}
\end{proposition}

\begin{proof}[Proof sketch]
Fix a deterministic control $\alpha\in\sA$.
The map $\mu\mapsto\mathcal J(t,\mu,\alpha)$ is a linear functional of the flow of the polynomial vector field $F(\alpha_u,\cdot)$ on $\px$.
It is therefore $C^{1,1}$ on $\px$, with bounds uniform in $\alpha\in\sA$ and $t\in[0,T]$.

Use $\alpha$ for every particle and apply the particle generator $\mathcal L^n_{\alpha_u}$ to $z\mapsto\mathcal J(u,\pi(z),\alpha)$. Let $Z^n$ be the
resulting process.
For Fleming--Viot relocation, the drift of $\pi(Z^n_u)$ equals $F(\alpha_u,\pi(Z^n_u))$ exactly.
The jumps of $\pi$ have size $O(1/n)$ and total rate $O(n)$.
A second-order Taylor expansion, exactly as in the proof of Theorem~\ref{thm:fv-rate} but applied to $\mathcal J$ instead of $v$, gives
\begin{equation*}
\bigl|\mathcal L^n_{\alpha_u}\mathcal J(u,\pi(\cdot),\alpha)-F(\alpha_u,\pi)\cdot\nabla_\mu\mathcal J(u,\pi,\alpha)\bigr|\le C/n .
\end{equation*}
By Dynkin's formula, $|\mathcal J_n(t,z,\alpha)-\mathcal J(t,\pi(z),\alpha)|\le C(T-t)/n$, where $\mathcal J_n$ is the particle cost.
Finally, $v_n(t,z)\le\mathcal J_n(t,z,\alpha)$, since deterministic controls are admissible for the particle problem.
Taking the infimum over $\alpha\in\sA$ completes the proof.
\end{proof}

\section{Equivalence with individually controlled particles}
\label{sec:same}

We show that allowing a separate control for each particle does not
change the Fleming--Viot value function.
For $x\in\sX$, recall the set $\cR_x$ of admissible rate vectors at $x$
defined by \eqref{eq:Rx}. By Assumption~\ref{asm:standing},
for $x \in \sX$, we have
\begin{align}
\label{eq:Rx1}
\cR_x=\big\{r\in\R^{\sY}: \ 0\le r(y)\le c_\star
\ \forall\ y\in\sY\setminus\{x\},\ \
r(x)=-r(0)-\sum_{\substack{y\in\sX\\y\ne x}}r(y)\big\}.
\end{align}
In particular, any vector $r\in\cR_x$ can be realized as
$\varrho(x;a)=r$ for some $a\in\fA$.

Fix $n\ge1$. Suppose that particle $i$ uses a
control $\alpha^i\in\sA_p$. At configuration $z\in\sX^n$, its
jump rate to $y\ne z_i$ is
\begin{equation*}
Q^i(z_i,y)+q^i(z_i)\pi(z)(y), \qquad \alpha^i=(Q^i,q^i).
\end{equation*}
Writing $\boldsymbol\alpha=(\alpha^1,\ldots,\alpha^n)$ and denoting
the resulting process by
$\bar X^{\boldsymbol\alpha,z,t}$, define
\begin{align*}
\bar{\cJ}_n(t,z,\boldsymbol\alpha)
&:=\E\Big[\int_t^T\frac1n\sum_{i=1}^n
\ell\big(s,\bar X^{\boldsymbol\alpha,z,t,i}_s,
\varrho(\bar X^{\boldsymbol\alpha,z,t,i}_s;\alpha^i_s)\big)
\,\d s +\pi(\bar X^{\boldsymbol\alpha,z,t}_T)(g)\Big],\\
\bar v_n(t,z)&:=\inf_{\boldsymbol\alpha\in(\sA_p)^n}
\bar{\cJ}_n(t,z,\boldsymbol\alpha).
\end{align*}

For $\psi:\sX^n\to\R$, $z\in\sX^n$, $i\in[n]$, and
$r\in\cR_{z_i}$, set
\[
K_i(t,z,r,\psi):=\frac1n\ell(t,z_i,r)
+\sum_{\substack{y\in\sX\\y\ne z_i}}
[r(y)+r(0)\pi(z)(y)]
[\psi(z^{i\mapsto y})-\psi(z)].
\]
Then the corresponding Hamiltonian is
\begin{equation}\label{eq:individual-H}
\bar{\sH}_n(t,z,\psi)
=\sum_{i=1}^n\inf_{r\in\cR_{z_i}}K_i(t,z,r,\psi).
\end{equation}
As in Lemma~\ref{lem:fv}, the value $\bar v_n$ is the unique
classical solution of the finite system
\begin{equation}\label{eq:individual-DPE}
-\partial_t\bar v_n(t,z)
=\bar{\sH}_n(t,z,\bar v_n(t,\cdot)),
\qquad t\in[0,T),\quad z\in\sX^n,
\end{equation}
with terminal condition $\bar v_n(T,z)=\pi(z)(g)$.

\begin{lemma}
\label{lem:individual-H}
If $\psi:\sX^n\to\R$ is invariant under permutations, then
\begin{equation*}
\bar{\sH}_n(t,z,\psi)=\sH_n(t,z,\psi).
\end{equation*}
\end{lemma}

\begin{proof}
Set $\mu=\pi(z)$. For each $x$ with $\mu(x)>0$, choose an index
$i_x$ such that $z_{i_x}=x$ and define
\begin{equation*}
\Delta_{x,y}\psi(z):=\psi(z^{i_x\mapsto y})-\psi(z),
\qquad y\ne x.
\end{equation*}
Permutation invariance makes this difference independent of the
choice of $i_x$: exchanging two particles at $x$ carries one updated
configuration into the other.

Define
\begin{equation*}
K_x(t,z,r,\psi):=\frac1n\ell(t,x,r)
+\sum_{\substack{y\in\sX\\y\ne x}}
[r(y)+r(0)\mu(y)]\Delta_{x,y}\psi(z).
\end{equation*}
There are $n\mu(x)$ particles at $x$, and each has the same
minimization problem. Thus, grouping the particles by their
current state gives
\begin{equation*}
\bar{\sH}_n(t,z,\psi)
=
\sum_{x:\mu(x)>0}n\mu(x)
\inf_{r\in\cR_x}K_x(t,z,r,\psi).
\end{equation*}

Similarly, for any common control $a\in\fA$,
\begin{equation*}
\mu(\ell_a(t,\cdot))+\sum_{i=1}^n\cL^i_a\psi(z)
=
\sum_{x:\mu(x)>0}n\mu(x)
K_x(t,z,\varrho(x;a),\psi).
\end{equation*}
By \eqref{eq:Rx1}, the rows
$\varrho(x;a)\in\cR_x$ can be chosen independently for different
states $x$. Taking the infimum over $a$ therefore yields
\begin{equation*}
\sH_n(t,z,\psi)
=
\sum_{x:\mu(x)>0}n\mu(x)
\inf_{r\in\cR_x}K_x(t,z,r,\psi).
\end{equation*}
Comparing the two expressions proves the claim.
\end{proof}

\begin{theorem}
\label{thm:same}
Under Assumption~\ref{asm:standing}, we have
\begin{equation*}
\bar v_n(t,z)=v_n(t,z),
\qquad n\ge1,\quad (t,z)\in[0,T]\times\sX^n.
\end{equation*}
\end{theorem}
\begin{proof}
By Lemma~\ref{lem:invariant}, $v_n(t,\cdot)$ is invariant under
permutations. The preceding lemma therefore implies that $v_n$
solves \eqref{eq:individual-DPE} with terminal value $\pi(z)(g)$.
Uniqueness yields $v_n=\bar v_n$.
\end{proof}

\section{Numerical experiments}
\label{sec:numerics}

We choose $d=2$ so that $\sX=\{1,2\}$.
Conditional laws are of the form $\mu=(p,1-p)$, and we identify $\mu$ with $p=\mu(1)\in[0,1]$.
Controls $a=(Q,q)$ are determined by the four rates
\begin{equation*}
\alpha_1 := Q(1,2),\qquad \alpha_2 := Q(2,1),\qquad q_1 := q(1),\qquad q_2:=q(2),
\end{equation*}
each ranging in $[0,c_\star]$ with $c_\star=3$, as in Assumption~\ref{asm:standing}.
The running cost is time independent and quadratic around reference rates, in the spirit of Example~\ref{ex:3.7}. Specifically, we take
\begin{equation*}
\ell_a(1) = L_1 + \tfrac12\,(\alpha_1-\bar\alpha_1)^2 + \tfrac12\,(q_1-\bar q_1)^2,
  \quad
  \ell_a(2) = L_2 + \tfrac12\,(\alpha_2-\bar\alpha_2)^2 + \tfrac12\,(q_2-\bar q_2)^2 .
\end{equation*}
Here $L_x\ge 0$ is a constant \emph{holding cost} at $x$ and $(\bar\alpha_x,\bar q_x)$ are reference (uncontrolled) rates.
The terminal cost is $g=(g_1,g_2)$, so that
\begin{equation*}
\mathcal J(t,p,\alpha)=\int_t^T \bigl[p_u\,\ell_{\alpha_u}(1)+(1-p_u)\,\ell_{\alpha_u}(2)\bigr]\,du \;+\; p_T\,g_1+(1-p_T)\,g_2 .
\end{equation*}
Both parameter sets below satisfy Assumption~\ref{asm:standing}.

By \eqref{eq:F}, the state equation \eqref{eqn:mu-eqn} reduces to
\begin{equation}
\label{eq:flow}
  \frac{\d}{\d u} p_u = -\alpha_1 p_u + \alpha_2(1-p_u) + p_u(1-p_u)\,(q_2-q_1),
  \qquad u \in [t,T].
\end{equation}
Then, the Hamiltonian takes the form
\begin{equation}\label{eq:H}
 \begin{aligned}\sH(p,w)&= p\bigl[L_1+h(\bar\alpha_1,-w)+h\bigl(\bar q_1,-(1-p)w\bigr)\bigr]\\
        &\quad +(1-p)\bigl[L_2+h(\bar\alpha_2,w)+h(\bar q_2,p\,w)\bigr],\end{aligned}
\end{equation}
where for $u_0\in\mathbb R$ and $c\in\mathbb R$,
\begin{equation*}
h(u_0,c):=\min_{u\in[0,c_\star]}\Bigl\{\tfrac12(u-u_0)^2+u\,c\Bigr\},
\end{equation*}
and the minimizer is given by $u^*(u_0-c)$ where
$u^*(x):=\min\{\max\{x,0\},c_\star\}$ for $x\in \R$.
Then the corresponding dynamic programming equation is
\begin{equation*}
-\partial_t v = \sH(p,\partial_p v),\qquad v(T,p)=p\,g_1+(1-p)\,g_2.
\end{equation*}
When $v$ is smooth, writing $w=\partial_p v(t,p)$ gives the optimal feedback rates
\begin{align*}
\alpha_1^*(t,p)&=u^*(\bar\alpha_1+w),&
q_1^*(t,p)&=u^*(\bar q_1+(1-p)w),\\
\alpha_2^*(t,p)&=u^*(\bar\alpha_2-w),&
q_2^*(t,p)&=u^*(\bar q_2-pw).
\end{align*}

\paragraph{Case A (smooth value function).}
We take
\[
L=(0,0),\quad \bar\alpha=(0.5,0.5),\quad
\bar q=(0.2,1),\quad g=(0,1),\quad T=1.
\]

In this case, there is no holding cost, and only the terminal
cost penalizes the conditional mass at state $2$.
The controller can push mass towards state $1$ by moving particles from state $2$
to state $1$ or by killing particles at $2$, which already happens at
the higher reference rate $\bar q_2=1$.
The characteristics of~\eqref{eq:H} do not cross on $[0,1]$, so $v$ is smooth.
Its range is $v(0,\cdot)\in[0.105,\,0.346]$.

\paragraph{Case B (value function with a kink).}
We take $T=3$ and
\[
L=(0.44,0.62),\quad \bar\alpha=(0.26,0.53),\quad
\bar q=(0.02,1.27),\quad g=(2.67,0.59).
\]

The running cost favors state $1$ because $L_1<L_2$
while the terminal cost strongly favors state $2$, and the horizon is long.
For some initial conditions, it is optimal to stay near state $1$ for a while and switch late.
For others, it is optimal to move towards $2$ early.
The characteristics fold twice, and $v(0,\cdot)$, the lower envelope of two smooth branches, has a concave kink at $p^\dagger\approx 0.173$, where $v(0,p^\dagger)\approx 2.967$.
Its range is $v(0,\cdot)\in[2.871,\,2.968]$.
The parameters for this case were found by a random search.

\begin{figure}[!htbp]
\centering
\includegraphics[width=\textwidth]{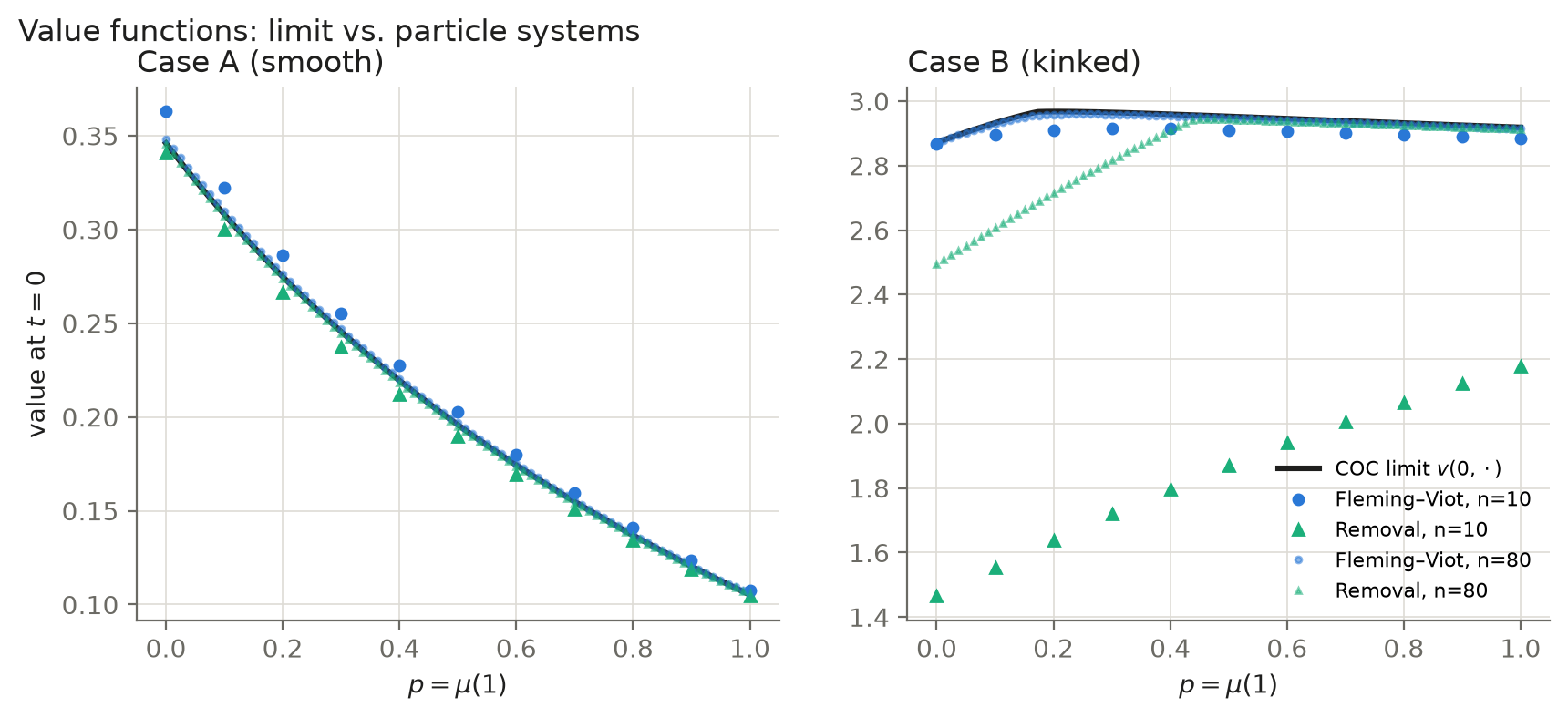}
\caption{Limit value $v(0,\cdot)$ and particle values for $n=10$ and $n=80$.
In Case B the removal scheme is far below $v$ for small $n$.}
\label{fig:values}
\end{figure}

Figure~\ref{fig:values} shows the numerical results for these two cases.

\subsection{Error analysis}

The error is measured by
\begin{equation*}
\varepsilon_n:=\sup_{0\le j\le n}\bigl|v_n(0,j/n)-v(0,j/n)\bigr|,
\end{equation*}
for $n=10\cdot 2^k$ with $k =0,\ldots, 10$.
Here $v_n(0,j/n)$ denotes the value for the scheme
in question with $j$ particles at state $1$ and $n-j$ at state $2$.
We report the \emph{rescaled error} $n\varepsilon_n$. The shifted
removal scheme uses $c=3$ in Remark~\ref{rem:shift}.

\begin{table}[!htbp]
\caption{Rescaled error $n\varepsilon_n$ (rounded). A nearly constant
row indicates a rate of $1/n$.}\label{tab:results}
\centering\footnotesize\setlength{\tabcolsep}{2pt}
\renewcommand{\arraystretch}{1.12}
\begin{tabular*}{\linewidth}{@{\extracolsep{\fill}}llrrrrrrrrrrr@{}}
\toprule
case & scheme & 10 & 20 & 40 & 80 & 160 & 320 & 640 & 1280 & 2560 & 5120 & 10240\\
\midrule
A & FV & 0.169 & 0.172 & 0.174 & 0.176 & 0.177 & 0.177 & 0.178 & 0.178 & 0.178 & -- & --\\
A & removal & 0.086 & 0.082 & 0.081 & 0.081 & 0.082 & 0.082 & -- & -- & -- & -- & --\\
\midrule
B & FV & 0.586 & 0.670 & 0.816 & 0.914 & 1.003 & 1.071 & 1.193 & 1.228 & 1.207 & 1.218 & 1.180\\
B & removal & 14.07 & 21.34 & 28.83 & 30.22 & 12.41 & 1.666 & 1.734 & -- & -- & -- & --\\
B & rem., shifted & 1.942 & 2.419 & 3.440 & 4.710 & 2.132 & 1.666 & 1.734 & -- & -- & -- & --\\
\bottomrule
\end{tabular*}
\end{table}

\begin{figure}[!htbp]
\centering
\includegraphics[width=0.92\textwidth]{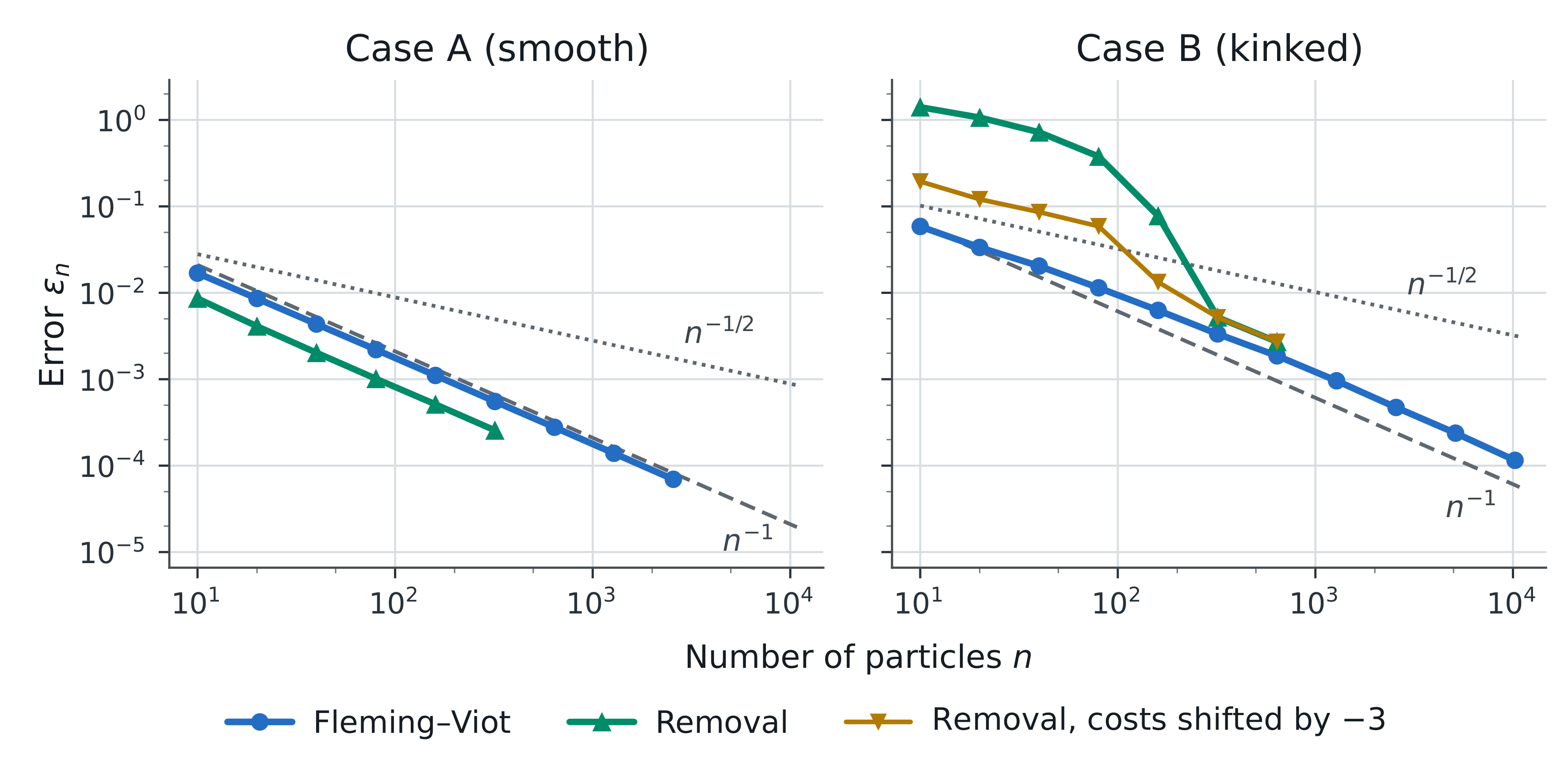}
\caption{Sup-norm errors (log--log) with $n^{-1}$ (dashed) and $n^{-1/2}$ (dotted) reference lines.}
\label{fig:rates}
\end{figure}

\begin{figure}[!htbp]
\centering
\includegraphics[width=0.92\textwidth]{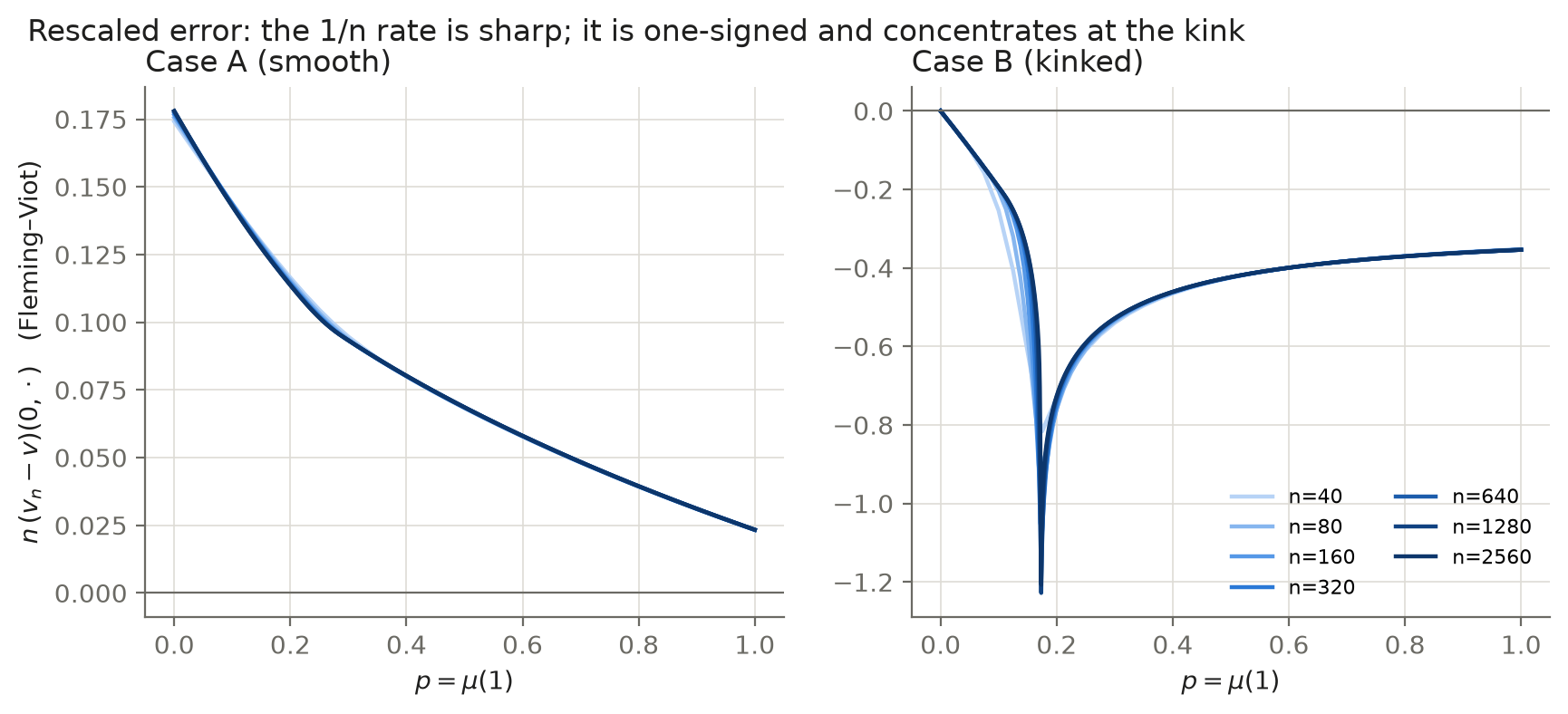}
\caption{Rescaled Fleming--Viot error $n(v_n-v)(0,\cdot)$ for $n=40,\dots,2560$.
The curves approach a fixed profile, with a spike in Case B at $p^\dagger\approx0.173$.}
\label{fig:rescaled}
\end{figure}

In Case A, Table~\ref{tab:results} and Figure~\ref{fig:rates} show
the $1/n$ rate predicted for FV by Theorem~\ref{thm:fv-rate}.
In Case B the FV error also appears closer to $1/n$ than to
$1/\sqrt n$. Figure~\ref{fig:rescaled} shows that the rescaled
error stabilizes away from the kink. One expects $1/n$ behavior
where $v$ remains smooth along optimal trajectories.

Even without smoothness, comparison under fixed deterministic
controls gives $v_n(t,z)\le v(t,\pi(z))+C(T-t)/n$
(Proposition~\ref{prop:upper}). Near a singularity, adapting to
empirical fluctuations can lower the particle cost below $v$.
If optimal trajectories remain near the singular set, fluctuations
can accumulate and lead to errors of order $1/\sqrt n$. This may be
particularly relevant in higher dimensions, where optimal trajectories
can move along the singular set.

\clearpage

\appendix

\section{Proof of Lemma~\ref{lem:fvconverge}}
\label{app:converge}
We fix $(t,\mu)\in\fX$ and a sequence
$(t^{(n)},z^{(n)})\in\cS(t,\mu)$.
Set $t_n:=t^{(n)}$, $\mu_n:=\pi(z^{(n)})$, and
$\varphi_n(\eta):=\varphi(t_n,\eta)$.
In view of Lemma~\ref{lem:fvH1},
\begin{align*}
&\sH_n(t_n,z^{(n)},\psi_\varphi^{(n)}(t_n,\cdot))
=\sH_n^s(t_n,\mu_n,\varphi_n)\\
&\quad=\inf_{a=(Q,q)\in\fA}\Big\{
\mu_n(\ell_a(t_n,\cdot))
+\sum_{x',x\in\sX}\mu_n(x')
[Q(x',x)+q(x')\mu_n(x)]
\Delta^n_{x'x}\varphi_n(\mu_n)
\Big\}.
\end{align*}
Here $\Delta^n_{x'x}$ is the scaled difference and
$\mu_n^{x'\mapsto x}$ denotes the updated empirical measure
defined in Section~\ref{ssec:fv-convergence}.
We proceed in several steps.

\noindent
\emph{Step 1.} By Assumption~\ref{asm:standing},
\[
\sup_{a\in\fA}
|\mu_n(\ell_a(t_n,\cdot))-\mu(\ell_a(t,\cdot))|
\le m_\ell(|t_n-t|)+c^\star \|\mu_n-\mu\|_1
\longrightarrow0.
\]
\noindent
\emph{Step 2.} When $\mu_n(x')>0$, the updated empirical measure satisfies
\[
\mu_n^{x'\mapsto x}-\mu_n=\frac1n(\delta_x-\delta_{x'}).
\]
Set $\gamma:=\nabla_\mu\varphi(t,\mu)$.
By Taylor expansion,
\[
\varphi_n(\mu_n^{x'\mapsto x})-\varphi_n(\mu_n)
=\frac1n[\gamma(x)-\gamma(x')+r_{\varphi,n}(x,x')],
\]
where, for a constant $C_\varphi$ independent of $n,x,x'$,
\[
|r_{\varphi,n}(x,x')|
\le C_\varphi\left(\frac1n+|t_n-t|+\|\mu_n-\mu\|_1\right).
\]
Terms with $\mu_n(x')=0$ have zero coefficient in the Hamiltonian.

\noindent
\emph{Step 3.} Set
\[
\cK_n(x,x',a):=
n\mu_n(x')[Q(x',x)+q(x')\mu_n(x)]
[\varphi_n(\mu_n^{x'\mapsto x})-\varphi_n(\mu_n)].
\]
By Step 2 and the uniform bounds on the rates,
\begin{align*}
\sup_{a\in\fA}\sum_{x',x\in\sX}
\Big|\cK_n(x,x',a)
&-\mu(x')[Q(x',x)+q(x')\mu(x)]
[\gamma(x)-\gamma(x')]\Big|\\
&\le C_\varphi\left(\frac1n+|t_n-t|+\|\mu_n-\mu\|_1\right)
\longrightarrow0,
\end{align*}
after increasing $C_\varphi$ if necessary.

\noindent
\emph{Step 4.} Since $Q$ is a transition-rate matrix,
\[
\cG_1(t,\mu,\varphi,a) :=\sum_{x',x\in\sX}\mu(x')Q(x',x)
[\gamma(x)-\gamma(x')] =\sum_{x',x\in\sX}\mu(x')Q(x',x)\gamma(x).
\]
Moreover, as $\sum_x\mu(x)=1$,
\begin{align*}
\cG_2(t,\mu,\varphi,a)
&:=\sum_{x',x\in\sX}\mu(x')q(x')\mu(x)
[\gamma(x)-\gamma(x')]
=\mu(q)\mu(\gamma)-\mu(q\gamma)\\
&=\sum_{x',x\in\sX}\mu(x')\mu(x)\gamma(x)
[q(x')-q(x)].
\end{align*}

\noindent
\emph{Step 5} (Conclusion). By the previous steps,
\[
\lim_{n\to\infty}\sup_{a\in\fA}
\left|\sum_{x',x\in\sX}\cK_n(x,x',a)
-(\cG_1+\cG_2)(t,\mu,\varphi,a)\right|=0.
\]
Moreover, by \eqref{eqn:H},
\[
\sH(t,\mu,\nabla_\mu\varphi(t,\mu))
=\inf_{a\in\fA}\big\{
\mu(\ell_a(t,\cdot))
+(\cG_1+\cG_2)(t,\mu,\varphi,a)\big\}.
\]
The convergence in Step 1 and the uniform convergence of the drift
terms therefore imply that
\[
\lim_{n\to\infty}
\sH_n(t_n,z^{(n)},\psi_\varphi^{(n)}(t_n,\cdot))
=\sH(t,\mu,\nabla_\mu\varphi(t,\mu)).
\qquad\square
\]

\section{Proof of Lemma~\ref{lem:remconverge}}
\label{app:converge1}
Fix a smooth test function $\varphi$,
$(t,\nu)\in\fY_+$ and $(t^{(n)},z^{(n)})_n\in\widehat{\cS}(t,\nu)$.
Set $t_n:=t^{(n)}$, $\nu_n:=\pi(z^{(n)})$, and
\[
\psi_\varphi^{(n)}(s,z):=\varphi(s,\pi(z)),
\qquad
\Gamma_n:=\nabla_\nu\varphi(t_n,\nu_n).
\]
For $z\in\sY^n$ with $z_i\ne0$ and $y\in\sY$,
Taylor expansion gives
\begin{align*}
\psi_\varphi^{(n)}(s,z^{i\mapsto y})
-\psi_\varphi^{(n)}(s,z)
&=\varphi\left(s,\pi(z)+\frac1n[\delta_y-\delta_{z_i}]\right)
-\varphi(s,\pi(z))\\
&=\frac1n\big[
\nabla_\nu\varphi(s,\pi(z))(y)
-\nabla_\nu\varphi(s,\pi(z))(z_i)
+r_{\varphi,n}(s,z,i,y)\big],
\end{align*}
where $|r_{\varphi,n}(s,z,i,y)|\le C_\varphi/n$ uniformly in
$s,z,i,y$.

Hence, for $a=(Q,q)\in\fA$,
\begin{align*}
&\sum_{\substack{i\in[n]\\z_i^{(n)}\ne0}}
\sum_{y\in\sX}Q(z_i^{(n)},y)
\big[\psi_\varphi^{(n)}(t_n,(z^{(n)})^{i\mapsto y})
-\psi_\varphi^{(n)}(t_n,z^{(n)})\big]\\
&\qquad\qquad=
\sum_{x,y\in\sX}\nu_n(x)Q(x,y)
[\Gamma_n(y)-\Gamma_n(x)]+e_{1,n}(a)\\
&\qquad\qquad=\sum_{x,y\in\sX}\nu_n(x)Q(x,y)\Gamma_n(y)+e_{1,n}(a),
\end{align*}
where the last equality uses $\sum_{y\in\sX}Q(x,y)=0$.
Similarly, the killing contribution is
\begin{align*}
&\sum_{\substack{i\in[n]\\z_i^{(n)}\ne0}} q(z_i^{(n)})
\big[\psi_\varphi^{(n)}(t_n,(z^{(n)})^{i\mapsto0})
-\psi_\varphi^{(n)}(t_n,z^{(n)})\big]\\
&\qquad\qquad=\sum_{x\in\sX}\nu_n(x)q(x)
[\Gamma_n(0)-\Gamma_n(x)]+e_{2,n}(a).
\end{align*}
By the uniform bounds on the rates in
Assumption~\ref{asm:standing},
\[
\sup_{a\in\fA} \big(|e_{1,n}(a)|+|e_{2,n}(a)|\big)
\le\frac{C_\varphi}{n},
\]
after increasing $C_\varphi$ if necessary.
Since $(t_n,\nu_n)\to(t,\nu)$, we also have
$\Gamma_n\to\Gamma:=\nabla_\nu\varphi(t,\nu)$.
Thus the full generator converges, uniformly in $a\in\fA$, to
\[
\sum_{x,y\in\sX}\nu(x)Q(x,y)\Gamma(y)
+\sum_{x\in\sX}\nu(x)q(x)[\Gamma(0)-\Gamma(x)].
\]

Finally, $\nu(\sX)>0$ implies that $\Pi(\nu_n)\to\Pi(\nu)$.
By Assumption~\ref{asm:standing},
\[
\sup_{a\in\fA} \big|\Pi(\nu_n)(\ell_a(t_n,\cdot))
-\Pi(\nu)(\ell_a(t,\cdot))\big| \le m_\ell(|t_n-t|) +c^\star\|\Pi(\nu_n)-\Pi(\nu)\|_1
\quad \longrightarrow0.
\]
Combining the running cost and the generator terms and using their
uniform convergence in $a$, we can pass to the infimum to obtain
\[
\lim_{n\to\infty} \widehat{\sH}_n(t_n,z^{(n)},\psi_\varphi^{(n)}(t_n,\cdot))
=\widehat{\sH}(t,\nu,\nabla_\nu\varphi(t,\nu)).
\qquad\square
\]

\pdfbookmark[1]{References}{references}
\begingroup
\raggedright
\bibliographystyle{abbrv}
\bibliography{references_conditional}
\endgroup

\end{document}